\pdfoutput=1
\RequirePackage{ifpdf}
\documentclass[pdftex]{sigma}
\usepackage[T1]{fontenc}
\usepackage{lmodern,mathtools,microtype}
\hypersetup{pdftitle={On the Geometry of Involutive Tableaux: From EDS to Grassmann Cactus Varieties}}
\numberwithin{equation}{section}
\newtheorem{mainthm}{Theorem}

\newtheorem{Theorem}{Theorem}[section]
\newtheorem{Lemma}[Theorem]{Lemma}
\newtheorem{Prop}[Theorem]{Proposition}
\newtheorem{Cor}[Theorem]{Corollary}
\theoremstyle{definition}
\newtheorem{Example}[Theorem]{Example}
\newtheorem{Remark}[Theorem]{Remark}
\newcommand{\kk}{\mathbb K}
\newcommand{\CC}{\mathbb C}
\newcommand{\PP}{\mathbb P}
\newcommand{\OO}{\mathcal O}
\newcommand{\FF}{\mathcal F}
\newcommand{\BB}{\mathcal B}
\newcommand{\QQ}{\mathcal Q}
\newcommand{\cK}{\mathfrak K}
\newcommand{\spn}[1]{\langle #1\rangle}
\newcommand{\im}{\operatorname{im}}
\newcommand{\rk}{\operatorname{rank}}
\newcommand{\Soc}{\operatorname{Soc}}
\newcommand{\Supp}{\operatorname{Supp}}
\newcommand{\Spec}{\operatorname{Spec}}
\newcommand{\Gr}{\operatorname{Gr}}
\newcommand{\Hilb}{\operatorname{Hilb}}
\newcommand{\Quot}{\operatorname{Quot}}
\newcommand{\Hom}{\operatorname{Hom}}
\newcommand{\Sym}{\operatorname{Sym}}
\newcommand{\red}{\mathrm{red}}
\newcommand{\id}{\mathrm{id}}
\newcommand{\coker}{\operatorname{coker}}
\begin{document}
\thispagestyle{empty}
\ShortArticleName{On the Geometry of Involutive Tableaux}
\ArticleName{On the Geometry of Involutive Tableaux:\\From EDS to Grassmann Cactus Varieties}
\hypersetup{pdfauthor={Ming Yang}}
\Author{Ming YANG}
\AuthorNameForHeading{M.~Yang}
\Address{School of Mathematical Sciences, Harbin Engineering University,\\
145 Nantong Street, Harbin 150001, China}
\Email{\mail{yangming198411@163.com}}

\Abstract{We study the linear exterior differential systems (EDS)
defined by $Du\in A$ for a fixed tableau $A$. In the symbol of order
$d\ge s$, every involutive $s$-plane has just one nonzero Cartan
character. The commuting matrices of Guillemin normal form identify
the scheme of these planes with the scheme of length-$s$ quotients
of the symbol sheaf. Given a $k$-plane of derivatives of order
$d\ge2r-k$, contraction and Cartan's test determine whether it lies
in an involutive subtableau of dimension at most $r$ and recover the
least such subtableau. For a holomorphic family of involutive
$s$-planes with $d>s$, we characterize solvability for arbitrary
Cauchy data by the transport of the relations of the quotient.
In the scalar case the quotients correspond to finite schemes.
We prove Conjecture~9 of Buczy\'nska, Buczy\'nski and Ga{\l}\k{a}zka
on the irreducible components of Grassmann cactus varieties for
sufficiently ample embeddings of positive-dimensional projective
varieties and all $1\le k\le r$.}
\Classification{58A15; 35A27; 14C05; 14N07}

\section{Introduction}\label{intro}

\noindent\hfill
\begin{minipage}{0.72\linewidth}
\small
\textit{``The exterior derivative is a very mysterious notion whose
true nature, I believe, still holds many riddles, despite the
simplicity of its formal definition.''}\par
\smallskip
\raggedleft Ren\'e Thom \cite[p.~7]{Thom73} (translated from the French)
\end{minipage}\par

\subsection{Background}

Consider the two systems for a pair of functions $u=(u^1,u^2)$ of $t,x$,
\[
  \partial_x u^1=\partial_t u^2,\quad \partial_x u^2=0
  \qquad\text{and}\qquad
  \partial_x u^1=\partial_x u^2=0 .
\]
In either system one may prescribe $u(t,0)$ arbitrarily. Both have
the single characteristic direction $[dt]$, and in each case the
possible values of $D^3u(0)$ form a two-dimensional space. Can one
recover this space as an involutive tableau from the third derivative
of just one solution?

For the first system the answer is yes whenever
$\partial_t^3u^2(0)\ne0$. For the second, every nonzero third derivative
already spans an involutive line. We shall explain the difference by
contracting the third derivative in the two coordinate directions. The same question for scalar functions
leads to the problem of recovering a finite scheme from a linear
space of forms in its Veronese span.

Let $V$ and $W$ be finite-dimensional vector spaces over an algebraically
closed field $\kk$, with $\dim V=n$. A \emph{tableau} is a linear subspace
$A\subseteq\Hom(V,W)=W\otimes V^\vee$, where $V^\vee$ denotes the dual
of $V$. In a generic ordered basis of $V$, the $i$th Cartan character
counts the independent entries in column $i$ after the preceding columns
have been fixed. Suppose all $s=\dim A$ independent entries occur in
the first column. If $A$ is involutive, its matrices have the form
\begin{equation}\label{columns}
 \begin{pmatrix} a&M_1a&\cdots&M_{n-1}a\\
                 0&0&\cdots&0\end{pmatrix},
 \qquad a\in\kk^s,\qquad M_iM_j=M_jM_i ,
\end{equation}
in a suitable basis of $W$. The column $a$ varies with the element of
$A$. The matrices $M_i$ are fixed.

The commutation in \eqref{columns} is the simplest case of Guillemin
normal form \cite{Guillemin}. Smith \cite[Theorems~3.2 and~3.5]{Smith15}
gives equations for involutivity in terms of the columns of a tableau
with arbitrary Cartan characters. In his discussion
\cite[Section~4]{Smith15} he returns to a question of Bryant, Chern,
Gardner, Goldschmidt and Griffiths \cite[Chapter~IV, \S5, footnote~7]{BCGGG}. What is
the dimension of the space of involutive tableaux with prescribed
characters? We fix the ambient first-order system and allow the
order of prolongation to vary. At high orders a bound on the dimension
of a subtableau forces all but the first character to vanish.
The matrices in \eqref{columns} then describe both the Cauchy problem
and the parameter space in the question of Bryant et al.

\paragraph{The Cauchy problem.}
To see the significance of the first column, work over $\CC$ and
consider the system $Du\in A$ for a holomorphic map from an open set
in $V$ to $W$. On $V\times W\times A$ with coordinates $(x,u,p)$ the
contact forms are the components of $du-p\,dx$. In Cartan's
formulation of the problem with prescribed independent variables
\cite{Cartan45}, we seek integral manifolds on which
$dx^1\wedge\cdots\wedge dx^n\ne0$. Each is locally a graph with $p=Du$.
Exterior differentiation gives $dp\wedge dx=0$ on the graph.
Writing $dp$ in terms of the independent differentials gives the
equations of the first prolongation, as in Ivey and Landsberg
\cite[Chapters~5 and~6]{IL}.

Write the independent variables as $t,x_1,\ldots,x_{n-1}$, in the order
of the columns of \eqref{columns}. The coefficients of $dt\wedge dx_i$
in $dp\wedge dx$ give
\[
                  \partial_{x_i}a=M_i\partial_t a .
\]
Substitution in the coefficients of $dx_i\wedge dx_j$ leaves
$(M_iM_j-M_jM_i)\partial_t a=0$. Thus commutation is forced if
$a(t,0)$ can be assigned arbitrarily. Conversely, when the matrices
commute, successive differentiations in the $x_i$ determine all
Taylor coefficients of $a$ from those of $a(t,0)$, independently of
the order of differentiation. In Cartan's count of the arbitrary
functions in a general integral \cite[pp.~282--283]{Cartan01},
$s_i$ functions depend on $i$ variables. Here the $s$ functions of
one variable are precisely the entries of $a(t,0)$. Once $a$ is
known, integration determines $u$ up to its value at the origin.

\paragraph{Recovery from prescribed derivatives.}
Now let the ambient tableau $A$ be arbitrary. Successive prolongations
give the spaces $A_d$ of possible values of $D^du$. Given $k$
solutions, take their $d$th derivatives at the same point and suppose
these tensors span a $k$-plane $E\subset A_d$. For a prescribed bound
$r\ge k$ we seek an involutive subtableau $B$ satisfying
\begin{equation}\label{problem}
 E\subseteq B\subseteq A_d,\qquad
 s=\dim B\le r,\qquad (s_1,\ldots,s_n)=(s,0,\ldots,0).
\end{equation}
Here $s$ and the characters $s_i$ refer to $B$. The integers $d,k,r$
are given, whereas $s$ is to be determined. A solution is \emph{least}
if it is contained in every other solution.

For such a $B$ the columns in \eqref{columns} take values in $A_{d-1}$.
The first column of $b\in B$ is its contraction by $\partial_t$.
The preceding calculation now applies to the field $b=D^du$, so
$s$ counts the functions on a line needed to determine this field
(Proposition~\ref{integral}). In the recovery problem we are given
only $k$ values of $b$ at one point. How can these determine $B$
when $k<s$?

Both systems at the beginning of this section have the form
\begin{equation}\label{pencil}
              \partial_xu=N\partial_tu,\qquad N\in\operatorname{End}(W).
\end{equation}
Since $\partial_x^j\partial_t^{d-j}u=N^j\partial_t^du$, evaluation on
$(\partial_t)^d$ identifies the involutive tableaux in \eqref{problem}
with $N$-invariant subspaces containing the prescribed values of
$\partial_t^du$ (Example~\ref{nil}). One vector can generate a large
invariant subspace. For instance, take $W=\CC^2$, $Ne_2=e_1$ and
$Ne_1=0$. The integral graphs are
\[
                   u(t,x)=\big(f(t)+xg'(t),g(t)\big).
\]
With $f=0$ and $g(t)=t^3/6$ we have
$D^3u(0)=e_2\,dt^3+3e_1\,dt^2dx$, with normalized symmetric products.
Contractions by $\partial_t$ and $\partial_x$ give
\[
                 e_2\,dt^2+2e_1\,dt\,dx,\qquad e_1\,dt^2 .
\]
These tensors span $A_2$, so one prolongation recovers $A_3$ from
a single cubic. The same calculation works whenever $g^{(3)}(0)\ne0$,
since the two contractions then remain independent. For $N=0$ every
third derivative is $w\,dt^3$. Any matrix $N$ killing $w$ admits
that same cubic, so two independent cubics are needed to determine
the full two-plane.

Cartan \cite[pp.~96--97]{Cartan31} tests a Cauchy curve by
the rank of the coefficient matrix of the normal derivatives.
For \eqref{pencil} and conormal $dt+z\,dx$ this matrix is $zI-N$.
Both determinants are $z^2$, but the kernels at $z=0$ have dimensions
one and two, respectively. For the Jordan block, work modulo $z^2$.
Then $N(e_1+ze_2)=z(e_1+ze_2)$ and
\[
 (e_1+ze_2)(dt+z\,dx)^3
 =e_1\,dt^3+z\big(e_2\,dt^3+3e_1\,dt^2dx\big)\pmod{z^2}.
\]
The coefficient of $z$ is precisely the given cubic. The same
calculation explains the derivative $g'$ in the integral graph.
The coefficient of $z$ in $(e_1+ze_2)g(t+zx)$ is
$e_2g(t)+e_1xg'(t)$. Thus the Jordan block gives a polarization
varying over a double point. When $N=0$, two independent polarizations
occur at a reduced point. To distinguish these cases we retain the
action of $z$ on the dual space. This is the action of $N^\vee$ in
\eqref{pencil} and, more generally, of an affine coordinate on a
finite quotient of the symbol sheaf.

\paragraph{The scalar case.}
Suppose that $u$ is a sum of functions of linear forms. Then
\[
 u(y)=\sum_{i=1}^r f_i(\xi_i(y))
 \quad\Longrightarrow\quad
 D^du(0)=\sum_{i=1}^r f_i^{(d)}(0)\,\xi_i^d .
\]
If several solutions have the same directions $[\xi_i]$, their
$d$th derivatives at the origin lie in the span of the same powers.
Conversely, every tensor in this span is obtained by taking the
$f_i$ to be monomials of degree $d$ with suitable coefficients.
Can one read off the directions from these derivatives?

Even for two summands in two variables the order matters. The identity
\[
 dt^2+dx^2=\tfrac12(dt+dx)^2+\tfrac12(dt-dx)^2
\]
gives two different pairs of directions for the same quadratic.
For the cubic $dt^3+dx^3$ the first contractions span the plane
generated by $dt^2$ and $dx^2$. The only squares in this plane are
multiples of its two generators, so the two directions are determined.
For $3dt^2dx$ the contraction plane is spanned by $dt^2$ and $dt\,dx$.
Its projectivization is tangent to the conic of squares at $[dt^2]$.
The intersection of the line with the conic is again of length two,
this time supported at one point.

These two planes occur in Cartan's classification of involutive
systems of four second-order equations for one function of three
variables \cite[pp.~368--369]{Cartan11}. Take $t,x$ as the first
two variables. In both of Cartan's normal forms the symbol has no
entry involving the third variable. The free entries are the $tt$
and $xx$ entries in case~(a), and the $tt$ and $tx$ entries in
case~(b). Thus the two symbols give the secant and the tangent to
the conic above.

The tangent case also has a direct interpretation in terms of
solutions. As two directions come together, the difference quotient
\[
        \frac{g(t+\epsilon x)-g(t)}{\epsilon}
             \longrightarrow xg'(t)
\]
produces the same term as the Jordan block in \eqref{pencil}.
Taking $g(t)=t^3/6$ gives $3dt^2dx$ on differentiating three times.
Thus a double point records the first variation of a direction,
which would be lost by retaining only the limiting direction.

For a $k$-plane $E$ of forms one therefore seeks a finite scheme
of length at most $r$ whose Veronese image spans a space containing
$E$. Taking the closure of the set of all such $E$ gives the
Grassmann cactus variety. Buczy\'nska, Buczy\'nski and
Ga{\l}\k{a}zka \cite[Theorem~1 and Conjecture~9]{BBG} describe a
covering by families of finite schemes and ask which families give
the irreducible components. The difficulty is that forgetting the
scheme may identify two families or put the image of one inside the
other. For sufficiently ample embeddings we distinguish the
images by choosing, on each relevant Hilbert component, a scheme
belonging to no other component and a plane for which this scheme
is the unique shortest one.

\paragraph{Varying tableaux.}
Suppose now that the given $k$-plane varies with the base point and
that the least tableau $B$ has constant dimension. Choose $t$ so
that contraction by $\partial_t$ is injective on $B$ near the
point in question. In a local frame $\mathsf P$ of $B$ write
$D^du=\mathsf P a$. Let
$\mathsf P_0$ and $\mathsf P_i$ be the contractions of the frame
with $\partial_t$ and $\partial_{x_i}$, respectively. As in
\eqref{columns}, $\mathsf P_i=\mathsf P_0M_i$. The mixed equations
$\partial_{x_i}(\mathsf P_0 a)=\partial_t(\mathsf P_i a)$ now read
\[
 \mathsf P_0(\partial_{x_i}a-M_i\partial_t a)
       =(\partial_t\mathsf P_i-\partial_{x_i}\mathsf P_0)a .
\]
If the values of $a$ are to be arbitrary, the right hand side must
lie in the image of $\mathsf P_0$ for every $a$. This is a condition on
the first derivatives of the tableau. When does it imply the equations
for $dx_i\wedge dx_j$? And how does it govern the motion of a multiple
characteristic? These questions lead to the Cauchy problem in
Section~\ref{analytic}.

\subsection{Definitions and notation}\label{definitions}

\paragraph{Contraction and prolongation.}
Write $S=\Sym V$ and $S_j=\Sym^j V$, with $S_0=\kk$. We regard
$b\in W\otimes S_d^\vee$ as a symmetric $d$-linear map from $V$ to $W$.
For $v\in V$ put $(\iota_v b)(v_2,\ldots,v_d)=b(v,v_2,\ldots,v_d)$.
More generally, for $f\in S_j$, $0\le j\le d$, contraction is defined by duality
with multiplication in $S$. Thus
\[
 (\iota_f b)(g)=b(fg)\quad(g\in S_{d-j}),\qquad
 \iota_{v_1\cdots v_j} b=\iota_{v_j}\cdots\iota_{v_1} b .
\]
This convention works in arbitrary characteristic. Over $\CC$ the
symmetric product is the average over permutations of the factors.
For instance $\iota_{\partial_x}(dt^2dx)=dt^2/3$, which accounts
for the coefficient $3$ in the cubic above.

For $d\ge1$ the \emph{symbol of order $d$} of $Du\in A$ is
\[
 A_d=\{b\in W\otimes S_d^\vee:
                \iota_f b\in A\ \text{for every }f\in S_{d-1}\}.
\]
We set $A_0=W$ and have $A_1=A$. For $d\ge1$ the map
$b\mapsto(v\mapsto\iota_v b)$ embeds $A_d$ in $\Hom(V,A_{d-1})$. Any linear subspace $B\subseteq A_d$
is thus itself a tableau. Its \emph{$j$th prolongation} is
\[
 B^{(j)}=\{b\in A_{d+j}: \iota_f b\in B\
                           \text{for every }f\in S_j\}\qquad(j\ge0).
\]
In particular, $B^{(0)}=B$, $A_d=A^{(d-1)}$ and
$A_d^{(1)}=A_{d+1}$. Thus $A_d$ has order $d$, while $B^{(j)}$ has order $d+j$.
When $d\ge r$, we can pass from order $d$ down to $r$ by contraction
and back to $d$ by prolongation.

\paragraph{Cartan's test.}
For a generic ordered basis $v_1,\ldots,v_n$ of $V$ put
\[
 B'_0=B,\qquad B'_i=\{b\in B:\iota_{v_j} b=0\text{ for }1\le j\le i\},
 \qquad s_i=\dim B'_{i-1}-\dim B'_i .
\]
The basis is chosen so that the maps
$b\mapsto(\iota_{v_1}b,\ldots,\iota_{v_i}b)$ have maximal rank
simultaneously for all $i$. The integers $s_i$ are the \emph{Cartan
characters} of $B$. They sum to $\dim B$. Cartan's bound is
\[
                  \dim B^{(1)}\le s_1+2s_2+\cdots+ns_n .
\]
The tableau is \emph{involutive} if equality holds.
Cartan \cite[p.~164, (19)]{Cartan04} obtains the weighted sum
by counting the coefficients left free by symmetry. To see the
count in tableau notation, follow Bryant et al.\
\cite[Chapter~IV, Proposition~3.6]{BCGGG} and regard $B^{(1)}$ as a
subspace of $\Hom(V,B)$. Among the maps $T\in B^{(1)}$ vanishing
on $v_1,\ldots,v_{i-1}$, the possible values of $T(v_i)$ lie in
$B'_{i-1}$ by symmetry. Hence the $i$th column contributes at most
$\dim B'_{i-1}=s_i+\cdots+s_n$ parameters. Summing over $i$ gives
the bound, with equality precisely when every value in each
$B'_{i-1}$ occurs.

For $\dim B=s$, the characters are $(s,0,\ldots,0)$ precisely when
$\iota_h:B\to A_{d-1}$ is injective for some $h\in V$. We call such
an $h$ \emph{noncharacteristic} for $B$. In this case Cartan's test
reduces to $\dim B^{(1)}=s$.

\paragraph{Characteristics and polarizations.}
We write $\PP U$ for the space of lines in $U$ and $\Gr(k,U)$ for
the Grassmannian of $k$-dimensional vector subspaces of $U$. Put
$P=\PP(V^\vee)$. A point $[\xi]\in P$ is \emph{characteristic} for
$A$ if the polarization space $\{w\in W:w\otimes\xi\in A\}$ is
nonzero. A nonzero vector $w$ in this space is a \emph{polarization} at
$[\xi]$. For instance, $u(x)=w f(\xi(x))$ solves $Du\in A$ over
$\CC$ for every holomorphic $f$.

The superscript $\perp$ denotes the annihilator under the natural
dual pairing. Thus $A^\perp\subset W^\vee\otimes V$ consists of the
linear equations defining $A$. Evaluating their $V$-factors on
covectors gives the \emph{symbol sheaf}
\begin{equation}\label{symbol}
 \FF_A=\coker\big(A^\perp\otimes\OO_P(-1)\longrightarrow W^\vee\otimes\OO_P\big).
\end{equation}
At $[\xi]$ the arrow sends
$(\sum_i\alpha_i\otimes v_i)\otimes\xi$ to
$\sum_i\xi(v_i)\alpha_i$. It follows that the dual of the fiber of
$\FF_A$ is the polarization space and that $\Supp\FF_A$ is the
characteristic variety.

In the isometric embedding problem, Bryant, Griffiths and Yang
\cite[Theorem~A(ii)]{BGY} recover a general second fundamental form
in codimension $n(n-1)/2$ from the characteristic sheaf, up to changes
of bases in the tangent and normal spaces. Here we fix $A$ and ask which subtableaux of $A_d$ arise from
finite quotients of $\FF_A$.

\paragraph{Finite quotients.}
A point of $\Quot^s(\FF_A)$ is a surjection $q:\FF_A\twoheadrightarrow Q$
onto a sheaf of finite length $\ell(Q)=\dim_\kk H^0(Q)=s$.
Two surjections give the same point exactly when their kernels agree.
We usually write $Q$ for the quotient, retaining the map $q$ as part
of the data. Write $Q(j)=Q\otimes\OO_P(j)$. For $j\ge0$, the composite
$W^\vee\otimes\OO_P\twoheadrightarrow\FF_A\twoheadrightarrow Q$
induces the evaluation map on the left below. We denote the image of
its dual by $B_j(Q)$.
\[
 W^\vee\otimes S_j\longrightarrow H^0(Q(j)),\qquad
 B_j(Q)=\im\big[H^0(Q(j))^\vee\longrightarrow W\otimes S_j^\vee\big]
 \subseteq A_j .
\]
For $j\ge s-1$ evaluation is onto (Lemma~\ref{growth}), so
$\dim B_j(Q)=s$. For instance, a length-one quotient at $[\xi]$
picks out a polarization line $\kk w$ and gives
$B_j(Q)=\kk(w\otimes\xi^j)$.

\subsection{Main results}\label{mainresults}

\paragraph{Involutive subtableaux.}
By Lemma~\ref{size}, for $d\ge s$ every involutive $s$-plane in $A_d$
has characters $(s,0,\ldots,0)$. Thus the character condition in
\eqref{problem} follows from involutivity when $d\ge r$.
The following theorem identifies these subtableaux and all their
prolongations.

\begin{mainthm}[Involutive subtableaux]\label{ma}
For $d\ge s\ge1$, the map $Q\mapsto B_d(Q)$ identifies $\Quot^s(\FF_A)$ with the closed subscheme of $\Gr(s,A_d)$ parametrizing all involutive $s$-planes in $A_d$. For every such quotient,
\[
                 B_d(Q)^{(j)}=B_{d+j}(Q)\qquad (j\ge0).
\]
\end{mainthm}

To see how the quotient arises, choose $h$ noncharacteristic for $B$
and complete it to a basis $h,e_1,\ldots,e_{n-1}$ of $V$. Write $B$ in
the form \eqref{columns} with $A_{d-1}$ as target. On the chart
$\xi(h)\ne0$ the coordinate $z_i=e_i/h$ has value
$\xi(e_i)/\xi(h)$ at $[\xi]$. Multiplication by $z_i$ on the quotient
is given by the transpose of $M_i$. For the two
choices of $N$ in \eqref{pencil} the corresponding modules are
$\CC[z]/(z^2)$ and $\CC[z]/(z)\oplus\CC[z]/(z)$, respectively.
For the full tableau in two independent variables the parameter space
is smooth and irreducible of dimension $s\dim W$ (Corollary~\ref{dimension}).

\paragraph{Recovery.}
Fix $1\le k\le r$ and $E\in\Gr(k,A_d)$. A quotient $q:\FF_A\twoheadrightarrow Q$
\emph{spans} $E$ if $E\subseteq B_d(Q)$. We compare spanning quotients of length
at most $r$. Such a quotient is \emph{minimal} if no proper quotient
of $Q$ still spans $E$, and \emph{shortest} if its length is smallest.
It is \emph{least} if it factors through every competitor $q'$.
For $q':\FF_A\twoheadrightarrow Q'$ this means
\[
 \FF_A\xrightarrow{q'} Q'\twoheadrightarrow Q,\qquad
 \ker q'\subseteq\ker q,\qquad B_d(Q)\subseteq B_d(Q').
\] Under the degree hypothesis below, every
minimal spanning quotient is least (Lemma~\ref{meet}).

\begin{mainthm}[Recovery by contraction]\label{mb}
Let $1\le k\le r$, $d\ge2r-k$ and $E\in\Gr(k,A_d)$. Form
\begin{equation}\label{contraction}
 D=\operatorname{span}\{\iota_f b:b\in E,\ f\in S_{d-r}\}
 \subseteq A_r,\qquad s=\dim D .
\end{equation}
Problem~\eqref{problem} has a solution if and only if
\[
 s\le r,\qquad
 \iota_h:D\longrightarrow A_{r-1}\ \text{is injective for some }h\in V,\qquad
 \dim D^{(1)}=s.
\]
In that case $D^{(d-r)}$ is the least solution and has dimension $s$.
\end{mainthm}

In the example following \eqref{pencil}, take
$E=\CC D^3u(0)$ and $r=2$. The two contractions displayed there give
$D=A_2$, and one prolongation gives $D^{(1)}=A_3$. In general
$D=B_r(Q)$ for the least quotient $Q$ spanning $E$.
After trivializing the twist on the support, we view
$E$ inside $H^0(Q)^\vee$. Adjoining its products by the affine
coordinates increases the dimension by at least one at each step
until it reaches $\ell(Q)$ (Lemma~\ref{dual}). Thus at most $r-k$ steps are needed,
and the contraction in \eqref{contraction} gives $d-r$ steps.

One may need all $r-k$ steps even for a single characteristic.
Consider the scalar equation $\partial_x^r u=0$ over $\CC$. Its
solutions have the form
\[
                  u(t,x)=\sum_{j=0}^{r-1}\frac{x^j}{j!}f_j(t).
\]
In order $q\ge r$ the symbol is spanned by the first $r$ coefficients
of $(dt+z\,dx)^q$ as a polynomial in $z$. Equivalently, it is
$B_q(\OO_Z)$ for the subscheme $Z$ of the projective line defined
on this chart by $z^r=0$. Write
\[
 b_j^{(q)}=\binom qj dt^{q-j}dx^j,\qquad 0\le j<r .
\]
Contraction by $\partial_t$ preserves the index $j$, whereas
contraction by $\partial_x$ lowers it by one. Indeed,
\[
 \iota_{\partial_t}b_j^{(q)}=b_j^{(q-1)},\qquad
 \iota_{\partial_x}b_j^{(q)}=b_{j-1}^{(q-1)},\qquad b_{-1}^{(q-1)}=0 .
\]
Under the first identification the second map is a single nilpotent
Jordan block. Take $E$ spanned by $b_{r-k}^{(d)},\ldots,b_{r-1}^{(d)}$,
where $d\ge r$. After $d-r$ contractions the indices run from
$\max\{0,r-k-(d-r)\}$ to $r-1$. Consequently
\[
                    \dim D=\min\{r,k+d-r\}.
\]
The contraction space first fills the order-$r$ symbol at $d=2r-k$.
Example~\ref{sharp} treats the separate question of uniqueness
one degree below this bound.

\paragraph{Minimal quotients.}

Let $\mathcal L_{r,k}^d(A)$ be the reduced closure of the set of
$k$-planes spanned by quotients of length at most $r$, with
$\mathcal L_{k-1,k}^d(A)=\varnothing$. For $d\ge r$ this set is closed
by projectivity of the incidence schemes in \eqref{inc}.

For a closed point $p\in\Supp Q$ let $Q_p$ be the stalk and
$\mathfrak m_p$ the maximal ideal of the local ring at $p$. The fiber
is $Q_p/\mathfrak m_p Q_p$. The \emph{socle} is the subspace of the
stalk killed by this ideal. We write
\[
 \Soc(Q_p)=\{a\in Q_p:\mathfrak m_p a=0\},\qquad
 \sigma(Q)=\max_{p\in\Supp Q}\dim_\kk\Soc(Q_p).
\]
When $d\ge r$ and $\ell(Q)\le r$, choose $h$ nonvanishing on the support
and divide by $h^d$ to identify $H^0(Q(d))$ with
$H^0(Q)=\bigoplus_{p\in\Supp Q}Q_p$. If $Q$ spans $E$, we can now
regard $E$ as a space of functionals on this direct sum. Minimality
means that the restriction $E\to\Soc(Q_p)^\vee$ is onto for every $p$
(Lemma~\ref{minimal}). In \eqref{pencil} the socle of $\CC[z]/(z^2)$
is the line generated by $z$, whereas the socle of
$(\CC[z]/(z))^{\oplus2}$ is the entire module.

\begin{mainthm}[Incidence and components]\label{mc}
Let $d\ge2r-k$. The projection $(Q,E)\mapsto E$ from the incidence scheme of length-$r$ quotients with $E\subseteq B_d(Q)$ is a closed immersion over
\[
                 \Gr(k,A_d)\setminus\mathcal L_{r-1,k}^d(A).
\]
If $\Supp\FF_A$ contains at least $r$ distinct points, the irreducible components of $\mathcal L_{r,k}^d(A)$ correspond bijectively to those components $H$ of $\Quot^r(\FF_A)$ whose general member satisfies $\sigma(Q)\le k$. The component associated to $H$ is the union of the $\Gr(k,B_d(Q))$ for $[Q]\in H$, and has dimension $\dim H+k(r-k)$.
\end{mainthm}

Thus over the locus of least length $r$ even an infinitesimal
deformation of the quotient fixing $E$ is trivial.
Corollary~\ref{sing} describes the completed local rings of the
reduced locus.

\paragraph{Grassmann cactus varieties.}
For the full scalar tableau $W=\CC$, $A=V^\vee$, the symbol
sheaf is $\OO_P$. Its length-$r$ quotients are the structure sheaves
of length-$r$ subschemes $Z\subset P$. When $Z$ consists of distinct
points $[\xi_i]$, the condition $E\subseteq B_d(\OO_Z)$ asks whether
all the forms in $E$ are linear combinations of the same powers
$\xi_1^d,\ldots,\xi_r^d$. This is the simultaneous Waring problem.

More generally, let $X\subset\PP V'$ be a projective scheme.
Write $\Hilb^r(X)$ for the Hilbert scheme of finite subschemes of length
$r$. For $Z\subset X$ finite, put $\ell(Z)=\ell(\OO_Z)$,
$\sigma(Z)=\sigma(\OO_Z)$ and
\[
 \spn Z=\big(\ker[(V')^\vee\longrightarrow H^0(\OO_Z(1))]\big)^\perp
 \subseteq V'.
\]
Thus $\spn Z$ is a vector space, and the linear forms defining it
vanish on the full scheme $Z$, including any multiplicities.
We say that $Z$ spans $E$ if $E\subseteq\spn Z$. The
\emph{Grassmann cactus variety} is the Zariski closure
\[
 \cK_{r,k}(X)=\overline{\{E\in\Gr(k,V'):\ E\subseteq\spn Z
                   \text{ for some }Z\subset X,\ \ell(Z)\le r\}} ,
 \qquad \cK_{k-1,k}(X)=\varnothing .
\]
For the Veronese embedding $\nu_d:[\xi]\mapsto[\xi^d]$ of $P$ we have
$\spn{\nu_d(Z)}=B_d(\OO_Z)$. Section~\ref{degrees} gives the
corresponding embedding when each characteristic has a single
polarization line.

For $k=1$, the condition $\sigma(Z)\le1$ says that $Z$ is locally
Gorenstein. For $k>1$ a minimal spanning scheme can have larger
socles. For instance, the two coordinate functions in
$\CC[z_1,z_2]/(z_1,z_2)^2$ span its socle. Any one functional
vanishes on a line in this socle and hence factors through a
quotient of length two. Two functionals dual to $z_1,z_2$ on the
socle have no such common quotient. Example~\ref{triple} realizes
this algebra by a system of two first-order equations.

Buczy\'nska, Buczy\'nski and Ga{\l}\k{a}zka \cite[Theorem~1]{BBG}
covered this variety by restricting to schemes with $\sigma(Z)\le k$.
Their Conjecture~9 asks whether for sufficiently ample embeddings
the corresponding Hilbert components give precisely the irreducible
components of the cactus variety. The following result proves this for
positive-dimensional projective varieties.

\begin{mainthm}[Grassmann cactus varieties]\label{md}
Let $1\le k\le r$ and let $X\subset\PP V'$ be a projective scheme with at least $r$ distinct closed points. Suppose $\dim\spn T=\ell(T)$ for every finite $T\subset X$ of length at most $2r-k+1$. Then
\[
 H\longmapsto C_H=\{E\in\Gr(k,V'):\ E\subseteq\spn Z\text{ for some }[Z]\in H\}
\]
induces a bijection from the components of $\Hilb^r(X)$ whose general member has $\sigma(Z)\le k$ to the components of $\cK_{r,k}(X)$. Each $C_H$ has dimension $\dim H+k(r-k)$. The incidence projection $(Z,E)\mapsto E$ for $\ell(Z)=r$ is a closed immersion over $\Gr(k,V')\setminus\cK_{r-1,k}(X)$.
\end{mainthm}

Indeed, if two schemes of length at most $r$ span $E$, their
union spans at most $2r-k$ dimensions. The hypothesis excludes a
subscheme of length $2r-k+1$ in this union. Independence of the union
then identifies the intersection of the spans with the span of the
intersection. A minimal spanning scheme is therefore contained in
every competing scheme of length at most $r$.

This explains the two conditions in the component statement.
The socle condition permits us to choose a $k$-plane $E$ for which
no proper subscheme of $Z$ suffices. The independence condition
then rules out any other spanning scheme of the same length. In
particular, if $[Z]$ lies on just one Hilbert component $H$, the
chosen $E$ belongs to $C_H$ alone. The closed immersion assertion
requires a further argument for first-order deformations of $Z$
with $E$ fixed, given in Section~\ref{general}.

For $\nu_d(X)$ the hypothesis holds when $d\ge2r-k$. For $r\ge2$
this is sharp for uniqueness of a shortest spanning scheme of length $r$
at every point of that stratum (Example~\ref{sharp}). For the component
correspondence it suffices to recover a general scheme on each
component. If $u$ is the least degree in which forms restrict
surjectively to a general scheme on each of the indicated components,
Theorem~\ref{generic} gives this correspondence as soon as
\[
                        d\ge u+1+\min\{u,r-k\}.
\]
For $X=\PP^N$ with $N\ge r-1$ and $r\ge2$, this gives degree three for $k<r$ and degree two for $k=r$ (Corollary~\ref{cubic}).

\paragraph{Integral graphs.}
For a moving subtableau there is also a differential condition.
For example, if $a(dt+\lambda\,dx)^d$ is the $d$th derivative of a
scalar function of $t,x$ with $d\ge2$, symmetry at order $d+1$ gives
\[
 \partial_x a=\partial_t(\lambda a),\qquad
 a(\partial_x\lambda-\lambda\partial_t\lambda)=0 .
\]
Freedom to prescribe $a$ forces a transport equation on $\lambda$.
For a multiple characteristic we must also transport the relations
of the quotient.

Suppose $E(y)$ is holomorphic and Theorem~\ref{mb} gives a solution
of constant dimension $s$ at each $y$. Then the least solutions
$B_d(Q_y)$ form a holomorphic subbundle by Corollary~\ref{family}.
More generally, take any holomorphic family of length-$s$ quotients
of $\FF_A$ for a fixed complex tableau $A$. By this we mean a quotient
of the pullback of $\FF_A$ to the product of the base with $P$ whose
target is flat over the base, with support finite over the base and
fibers of length $s$. Write $Q_y$ for the fiber
of this family over $y$.

Choose coordinates $y=(t,x_1,\ldots,x_{n-1})$ with $h=\partial_t$
noncharacteristic for $B_d(Q_y)$. The supports lie in the chart
$\xi(h)\ne0$, where $z_i=\xi(\partial_{x_i})/\xi(h)$. Write
$\mathcal K$ for the kernel of the composite quotient from
$W^\vee\otimes\OO$ on the product and $\mathcal K^0$ for its
restriction to $x=0$. Let $\tau$ be the coordinate on this initial
line and put $x\cdot z=\sum_i x_i z_i$.

\begin{mainthm}[Transport of the characteristic quotient]\label{me}
Let $A$ be constant over $\CC$ and $d>s$. For the system
\[
                   Du\in A,\qquad D^du(y)\in B_d(Q_y),
\]
the following conditions are equivalent.
\begin{enumerate}
\item On each nearby line $x=x^0$, every holomorphic section of $B_d(Q_y)$ extends uniquely as the highest derivative field $D^du$ of a local solution.
\item Near the initial support, $\mathcal K$ is generated by the sections
\[
                 g(t+x\cdot z,z),\qquad g(\tau,z)\in\mathcal K^0 .
\]
\end{enumerate}
Every initial holomorphic family of length-$s$ quotients supported in the chart extends to a unique germ with these properties. The lower jets $D^j u(0)\in A_j$, $0\le j<d$, may be prescribed independently.
\end{mainthm}

For example, in two variables an initial characteristic of multiplicity $s$ with equation $(z-f(\tau))^s=0$ moves according to $(z-f(t+xz))^s=0$. Its support satisfies the scalar transport equation in the introduction. Its multiplicity determines how derivatives of the initial amplitudes enter the solution in \eqref{multiplicity}.

In the proof, the torsion equations involving $\partial_t$ imply
the transverse equations for $d>s$. Exterior differentiation then
gives commutation of the Cauchy evolution operators. At $d=s$ the
pullback still gives solutions for arbitrary data
(Corollary~\ref{jetflow}). Corollary~\ref{early} and
Example~\ref{endpoint} describe the role of the transverse equations
at this order.

\section{Guillemin normal form and the symbol sheaf}\label{tableau}

The contraction description of $A_d$ in Section~\ref{definitions}
identifies its equations in the symmetric algebra. In degree $d\ge1$
they are the products of the linear equations $A^\perp$ with forms
of degree $d-1$. Thus
\begin{equation}\label{prolong}
 A_d=(S_{d-1}A^\perp)^\perp\subseteq W\otimes S_d^\vee.
\end{equation}
For $B\subseteq A_d$, a map $T:V\to B$ belongs to $B^{(1)}$ precisely
when its last two arguments are symmetric. This gives the exact sequence
\[
 0\longrightarrow B^{(1)}\longrightarrow B\otimes V^\vee
 \xrightarrow{\ \delta_B\ } A_{d-1}\otimes\Lambda^2 V^\vee,\qquad
 (\delta_BT)(u,v)=\iota_uT(v)-\iota_vT(u).
\]

The following estimate is the case of the Macaulay bound for
modules in which the dimension is at most the degree
\cite[Section~4]{Stahl}. We include a monomial proof to explain why
the order of the symbol matters for Cartan's test.

\begin{Lemma}\label{size}
If $d\ge s=\dim B$, then $\dim B^{(1)}\le s$. In particular,
involutivity forces $s_1=s$.
\end{Lemma}
\begin{proof}
Consider the graded module $(W^\vee\otimes S)/(S B^\perp)$, where
$B^\perp\subset W^\vee\otimes S_d$. Its components in degrees $d$ and
$d+1$ are dual to $B$ and $B^{(1)}$, respectively, since the equations
of $B^{(1)}$ are $V B^\perp$. Fix bases and a monomial order on the free
module. In each degree the monomials outside the leading terms of the
relations give a basis of the quotient by row reduction. Call these
monomials standard. Every divisor of a standard monomial in the same
free summand is standard.

Within each summand join two standard monomials of degree $d$ if
they have a common divisor of degree $d-1$. In a connected component
of $t$ vertices the greatest common divisor has degree at least
$d-t+1$. Indeed, adjoining one vertex at a time along a spanning tree
reduces this degree by at most one at each step. Since $t\le s\le d$,
we can choose a variable dividing all the monomials in the component.

The degree-$d$ divisors of a standard monomial of degree $d+1$ are
pairwise adjacent, hence lie in one component. Divide the monomial by
the variable chosen for that component. The result determines the
component and therefore the original monomial. This injection gives
the bound. In the case of equality in Cartan's test we obtain
$\sum_i i s_i\le s=\sum_i s_i$, as required.
\end{proof}

\subsection{The first column}

Suppose $c=\iota_h|_B$ is injective. Complete $h$ to a basis
$h,e_1,\ldots,e_{n-1}$. The following calculation specializes Smith's
equations \cite[Theorem~3.2]{Smith15} to one nonzero character.

\begin{Lemma}\label{normal}
The tableau $B$ is involutive if and only if for every $v\in V$ there
exists an endomorphism $M_v$ of $B$ such that
\begin{equation}\label{comm1}
                  \iota_v b=cM_v b\qquad (b\in B),
\end{equation}
and these endomorphisms commute. They are then unique, depend linearly
on $v$, and satisfy $M_h=\id$.
\end{Lemma}
\begin{proof}
Write $b=T(h)$ for $T\in B^{(1)}$. The equations
$(\delta_BT)(h,v)=0$ read $cT(v)=\iota_v b$, so $b$ determines $T$.
Cartan's test asks whether $b$ can be prescribed arbitrarily. The
equations with $h$ can be solved for every $b$ precisely when
$\iota_v B\subseteq cB$. This gives \eqref{comm1} with
$M_v=c^{-1}\iota_v|_B$ and $T(v)=M_vb$. The remaining equations are
\begin{equation}\label{comm2}
 0=(\delta_BT)(u,v)=c(M_uM_v-M_vM_u)b .
\end{equation}
As $c$ is injective, these vanish for all $b$ if and only if the
$M_v$ commute.
\end{proof}

Choose a basis of $A_{d-1}$ beginning with a basis of $cB$. With
$M_i=M_{e_i}$ the columns of $B$ now have exactly the form
\eqref{columns}. On this chart the same calculation gives equations
for the scheme of involutive tableaux. Indeed, split $c$ locally and
use the components along $cB$ of $(\delta_BT)(h,e_i)$ to eliminate the
$(n-1)s$ entries of $T(e_i)$. The remaining equations are linear in
$b=T(h)$. Their coefficients vanish precisely on the subscheme defined
by the minors of size $(n-1)s+1$ of $\delta_B$, since the eliminated
block is invertible. The components modulo $cB$ first give
$\iota_{e_i}B\subseteq cB$. The other coefficients then give the
commutators in \eqref{comm2}.

We denote by $\mathcal T_{s,d}$ the subscheme so defined on the union
of the charts where $\iota_h|_B$ is injective. On each chart evaluation
at the chosen $h$ identifies $B^{(1)}$ with the tautological bundle
$B$, and the construction commutes with base change.

\subsection{Evaluation of finite quotients}

Skjelnes \cite{Skjelnes} embeds Quot schemes in Grassmannians.
S{\ae}d\'en St{\aa}hl \cite{Stahl} shows that for a constant
Hilbert polynomial a single Fitting ideal gives the equations of
the embedding. To identify these equations with Cartan's test we
will use an elementary estimate for evaluation on a finite quotient.

Fix a surjection $U\otimes\OO_P\twoheadrightarrow\FF$ onto a
coherent sheaf on $P$. For a quotient $\FF\twoheadrightarrow Q$ of
finite length, $h_Q(j)$ denotes the dimension of the subspace of
$H^0(Q(j))$ obtained from the chosen generators in degree $j$. Thus
\[
 h_Q(j)=\rk[U\otimes S_j\longrightarrow H^0(Q(j))].
\]
\begin{Lemma}\label{growth}
For $j,a\ge0$,
\[
 h_Q(j+a)\ge\min\{\ell(Q),h_Q(j)+a\},\qquad
 h_Q(j)\ge\min\{\ell(Q),j+1\}.
\]
\end{Lemma}
\begin{proof}
Choose $h\in V$ nonvanishing on $\Supp Q$. On this affine chart put $M=H^0(Q)$ and $R=\kk[v/h:v\in V]$. Dividing by $h^j$ identifies the image of evaluation with $R_{\le j}\im(U\to M)$, where $R_{\le j}$ consists of polynomials of degree at most $j$. If two consecutive images coincide, the earlier one is stable under all the coordinates $v/h$. It contains the generators of $M$, so it equals $M$. Thus the dimension increases by at least one at each step until it reaches $\ell(Q)$, and is initially positive if $Q\ne0$.
\end{proof}

In a flat family of length $s$, the support is proper with finite fibers, hence finite over the base \cite[Tag 02LS]{Stacks}. The direct images of all twists are therefore locally free of rank $s$ and commute with base change. For $j\ge s-1$, Lemma~\ref{growth} and Nakayama's lemma give surjectivity of evaluation. When $\FF=\FF_A$ and $j\ge1$, evaluation kills $S_{j-1}A^\perp$ by \eqref{symbol}, so the dual map takes values in $A_j$ by \eqref{prolong}.

\subsection{Proof of Theorem \ref{ma}}

Ait El Manssour, H\"ark\"onen and Sturmfels \cite[Section~6]{PDE}
use punctual Quot schemes to describe constant-coefficient linear PDE.
Here the module structure comes from the columns of the prolonged
tableau, and the support can have several points.

Let $\FF_A\twoheadrightarrow Q$ have length $s$ and let $d\ge s$. For $h$ as above, multiplication by $h$ dualizes to an isomorphism $\iota_h:B_d(Q)\to B_{d-1}(Q)$ of $s$-dimensional spaces. Since multiplication by any linear form dualizes to contraction, we have
\[
 B_{d+1}(Q)\subseteq B_d(Q)^{(1)}.
\]
Evaluation at $h$ maps the left side onto $B_d(Q)$ and is injective on the right. This proves equality, and iteration gives all higher prolongations. In families, evaluation at $h$ splits off $B_{d+1}(Q)$ as a direct summand of $B_d(Q)\otimes V^\vee$ in the kernel of $\delta_{B_d(Q)}$. Thus the defining minors of $\mathcal T_{s,d}$ vanish. The open sets on which such an $h$ works cover the base, since $\kk$ is infinite and each fiber has finite support.

Conversely, on the chart where $c=\iota_h|_B$ is injective use
the commuting endomorphisms of Lemma~\ref{normal}. Put
$p_h(b)=b(h,\ldots,h)\in W$. Applying \eqref{comm1} in one argument
at a time gives
\begin{equation}\label{moments}
 b(v_1,\ldots,v_d)=p_h(M_{v_1}\cdots M_{v_d}b).
\end{equation}

On the affine chart $h\ne0$ in $P$, let $v/h$ act on $B^\vee$ by $M_v^\vee$. Transposing \eqref{moments} shows that the degree-$d$ products of these operators applied to $p_h^\vee(W^\vee)$ span $B^\vee$ over the base, since $B\subset W\otimes S_d^\vee$ is a subbundle. These generators satisfy the relations of $\FF_A$. Indeed, for $\sum_\alpha w_\alpha^\vee\otimes v_\alpha\in A^\perp$,
\[
 \sum_\alpha w_\alpha^\vee(p_h(M_{v_\alpha}b))
 =\sum_\alpha w_\alpha^\vee(b(v_\alpha,h,\ldots,h))=0
\]
because $\iota_h^{d-1}b\in A$. The characteristic polynomials of the affine coordinate operators cut out a scheme finite over the base on which the module is supported. Its immersion into the relative projective space is proper, hence closed. Extension by zero therefore gives a quotient of $\FF_A$, flat of length $s$ since its direct image is $B^\vee$.

On the overlap with the chart defined by $h'$, we have $\iota_{h'}|_B=cM_{h'}$, so $M_{h'}$ is invertible. The operators in the new coordinates $v/h'$ are $M_{h'}^{-1}M_v$ before transposition, and \eqref{moments} gives $p_{h'}=p_hM_{h'}^d$. Thus $(M_{h'}^\vee)^d$ intertwines the two module structures and carries $p_h^\vee$ to $p_{h'}^\vee$. Commutativity gives the cocycle condition.

Starting with $B$, we recover its original inclusion by \eqref{moments}. Starting with $Q$, division by $h^d$ identifies $M_v^\vee$ with multiplication by $v/h$ and $p_h^\vee$ with the original generators. The constructions are inverse in families and commute with pullback. Since the Quot scheme is projective, the immersion $\mathcal T_{s,d}\hookrightarrow\Gr(s,A_d)$ is closed.\qed

\begin{Remark}
Smith \cite{Smith19} describes characteristic covectors by the
rank-one elements of a tableau. In \eqref{columns}, a nonzero matrix
has rank one exactly when $a$ is a common eigenvector of the $M_i$.
The joint generalized eigenspaces of the $M_v$ are the duals of the local summands $Q_p$. At $p$ the joint eigenspace is $(Q_p/\mathfrak m_pQ_p)^\vee$. The minimum number of generators of $Q_p^\vee$ is $\dim\Soc(Q_p)$ by Nakayama's lemma, since $(Q_p^\vee/\mathfrak m_pQ_p^\vee)^\vee=\Soc(Q_p)$.
\end{Remark}

\subsection{Dimension for the full tableau}

We can now count the parameters of an involutive subtableau of
the full symbol without choosing normal forms for the matrices $M_i$.

\begin{Cor}\label{dimension}
Let $W\ne0$, $A=W\otimes V^\vee$, $n\ge2$ and $d\ge s\ge1$.
The locus in $\mathcal T_{s,d}$ with $s$ distinct characteristic
directions is irreducible of dimension $s(n+\dim W-2)$. For $n=2$,
$\mathcal T_{s,d}$ is smooth and irreducible of dimension $s\dim W$.
\end{Cor}
\begin{proof}
A length-one quotient of $W^\vee\otimes\OO_P$ is specified by a point
of $P$ and a line in $W$. Taking direct sums gives a map from the
open subset of $(P\times\PP W)^s$ with distinct first coordinates onto
the indicated locus. The only choices in the fiber are the orderings
of the summands. This proves the first assertion.

For $n=2$ the second assertion also follows from the geometry of
Quot schemes on a smooth curve \cite[Section~2]{MR}. To see it
directly in the coordinates of \eqref{columns}, take the affine chart $z=e_1/h$ on $P$. Choose a frame for
the direct image of a quotient supported in this chart. In that frame
multiplication by $z$ is a matrix $T$ and the constant generators give
a map $p:W^\vee\to\kk^s$. They generate the module if and only if
\[
                  \rk\begin{pmatrix}p&Tp&\cdots&T^{s-1}p\end{pmatrix}=s
\]
by Cayley--Hamilton. Conversely such a pair defines a quotient by
letting $z$ act by $T$. Both constructions work in families. Thus the
frame bundle is open in $\operatorname{End}(\kk^s)\times
\Hom(W^\vee,\kk^s)$. The frame bundle is locally a product with $\operatorname{GL}_s$,
so the chart is smooth and irreducible of dimension $s\dim W$. Any two such charts
meet, since we can choose $s$ distinct points avoiding both points
at infinity. They cover $\mathcal T_{s,d}$.
\end{proof}

\section{Finite quotients and their spans}\label{general}

Theorems~\ref{mc} and~\ref{md} use the same property of a linear series, namely that it separates quotients up to a prescribed length. Let $\FF$ be a coherent sheaf on a projective scheme $Y$ and fix a finite-dimensional linear series $U\to H^0(Y,\FF)$. For $1\le k\le r$ and a finite quotient $q:\FF\twoheadrightarrow Q$, put
\[
 B(q)=\im[H^0(Q)^\vee\to U^\vee],\qquad G=\Gr(k,U^\vee).
\]
Here $B(q)$ is the span of $q$ for the chosen linear series. For
$\FF=\FF_A(d)$ and $U=A_d^\vee$, the twisted quotient
$q(d):\FF_A(d)\twoheadrightarrow Q(d)$ of a quotient
$q:\FF_A\twoheadrightarrow Q$ has $B(q(d))=B_d(Q)$. We also write $B(Q)$ when the
map is understood. As in Section~\ref{mainresults}, a quotient spans
$E$ when $E\subseteq B(q)$. We say that $q$ dominates $q'$ when
$q'$ factors through $q$. The linear series \emph{separates} $q$ if
$U\to H^0(Q)$ is surjective. We assume
\begin{equation}\label{sep}
 \dim B(q)=\ell(Q)\quad\text{if }\ell(Q)\le m,\qquad m=2r-k+1 .
\end{equation}
If $\ell(Q)>m$, passing to a further quotient of length $m$ gives the bound
\begin{equation}\label{trunc}
 \dim B(q)\ge\min\{\ell(Q),m\}.
\end{equation}
Write $\mathcal L_s$ for the reduced closure in $G$ of the $k$-planes spanned by quotients of length at most $s$, and put $\mathcal L_{k-1}=\varnothing$.

\subsection{Minimal quotients and local socles}

Jelisiejew and Keneshlou \cite[Proposition~4.2]{JK} shorten a
spanning scheme by passing to a quotient by a line in the socle.
The same argument applies to a finite module.

For a spanning quotient with $k\le\ell(Q)\le r$, condition
\eqref{sep} identifies $E$ with a subspace of $H^0(Q)^\vee$.
Its annihilator $E^\perp$ is the common kernel of these functionals
in $H^0(Q)$. Submodules of $H^0(Q)$ are taken over the coordinate
ring of the finite scheme defined by the annihilator of $Q$.

\begin{Lemma}\label{minimal}
For $k\le\ell(Q)\le r$, a quotient $q$ spanning $E$ is minimal for $E$ if and only if $E^\perp\subset H^0(Q)$ contains no nonzero submodule. Equivalently, the restrictions
\[
 E\longrightarrow\Soc(Q_p)^\vee\qquad(p\in\Supp Q)
\]
are all surjective. Such $k$-planes exist if and only if $\sigma(Q)\le k$, in which case they form a dense open subset of $\Gr(k,B(q))$.
\end{Lemma}
\begin{proof}
The span of the quotient by a submodule $J$ is $J^\perp$. Thus it contains $E$ precisely when $J\subseteq E^\perp$. Every nonzero $J$ contains a line in some local socle. Indeed, choose $p$ with $J_p\ne0$ and take a line in the last nonzero term of the filtration by powers of $\mathfrak m_p$. Conversely, every line in $\Soc(Q_p)$ is a submodule. This proves both criteria.

For fixed $p$, surjectivity is open and requires $\dim\Soc(Q_p)\le k$. Under this inequality we can lift a basis of $\Soc(Q_p)^\vee$ and extend the lifts to a basis of a $k$-plane. The Grassmannian is irreducible, so these finitely many nonempty open sets have dense intersection.
\end{proof}

For $k\le s\le r$ put $\QQ_s=\Quot^s_Y(\FF)$. The direct image
$F_s$ of the universal quotient under $Y\times\QQ_s\to\QQ_s$ is a
vector bundle of rank $s$ with fiber $H^0(Q)$ at $[q]$. By
\eqref{sep}, $U\otimes\OO_{\QQ_s}\to F_s$ is onto. The relative
Grassmannian of $k$-planes in $F_s^\vee$ is therefore the closed
incidence scheme of pairs $(q,E)$ with $E\subseteq B(q)$,
\begin{equation}\label{inc}
 \BB_s=\Gr_{\QQ_s}(k,F_s^\vee)\ \subseteq\ \QQ_s\times G,\qquad
 \rho_s:\BB_s\to\QQ_s,\quad\pi_s:\BB_s\to G .
\end{equation}
The projections $\rho_s(q,E)=q$ and $\pi_s(q,E)=E$ are projective,
so $\mathcal L_s=\bigcup_{j=k}^s\pi_j(\BB_j)$ as closed sets.

Minimality is open in $\BB_s$. For $s=k$ every pair is minimal. For $s>k$, a pair fails to be minimal exactly when $q$ dominates a quotient $q'$ of length $s-1$ spanning $E$, since every nonzero submodule contains a simple one. The triples $(q,E,q')$ with these properties form a closed subset of $\BB_s\times\QQ_{s-1}$. Indeed, the condition on $E$ is closed by \eqref{inc}, and factorization requires that the composite from the first universal kernel to the second quotient vanish. After a sufficiently ample twist the kernel is relatively generated. Flatness and relative Serre vanishing ensure that both direct images are locally free and commute with base change. We can therefore test vanishing on the induced bundle map. Projecting the triples gives a closed subset of $\BB_s$.

By Lemma~\ref{minimal} the image of the minimal pairs under $\rho_s$ is
$\QQ_s^{\le k}=\{q:\sigma(Q)\le k\}$. This locus is open since $\rho_s$ is smooth.

\subsection{The least quotient}

For finite schemes the intersection formula below is the Grassmann
lemma of Buczy\'nski and Jelisiejew \cite[Lemma~4.7]{BJ}. It also occurs
in the study of Veronese reembeddings by Buczy\'nski, Ginensky and
Landsberg \cite{BGL}. For two quotients one replaces union and
intersection by the quotients defined by the intersection and sum of
their kernels.

\begin{Lemma}\label{meet}
If $q,q'$ of lengths at most $r$ span $E$ and have kernels $K,K'$, the quotient by $K+K'$ spans $E$. Consequently each $E\in\mathcal L_r$ has a unique least spanning quotient among those of length at most $r$.
\end{Lemma}
\begin{proof}
Put $T=\FF/(K\cap K')$ and $R=\FF/(K+K')$. Taking sections and dualizing the exact sequence
\[
 0\longrightarrow T\longrightarrow Q\oplus Q'\longrightarrow R\longrightarrow0
\]
gives $B(T)=B(q)+B(q')$. The two summands contain $E$, so
$\dim B(T)\le 2r-k=m-1$. By \eqref{trunc} we have $\ell(T)\le m-1$. All four spans therefore have dimension equal to the corresponding length. Since $B(R)$ lies in both spans, the length formula for the sequence gives
\[
 B(q)\cap B(q')=B(R).
\]
In particular, $R$ spans $E$. If $q$ is minimal for $E$, then $Q\to R$ is an isomorphism, so $K'\subseteq K$ and $q'$ dominates $q$. Every $E\in\mathcal L_r$ has a spanning quotient by \eqref{inc}, and one of shortest length is minimal.
\end{proof}

The construction of relative spans in \cite[Proposition~3.10]{BB26}
allows one to follow the span of a finite scheme in a family. Under
\eqref{sep} these spans of fixed length at most $r$ are vector
subbundles, as in \eqref{inc}.

\subsection{Components}

Suppose $\Supp\FF$ contains at least $r$ distinct closed points. If the least quotient spanning $E$ has length $s<r$, choose $r-s$ distinct points of $\Supp\FF$ outside its support and adjoin a one-dimensional quotient at each of them. The direct sum map is surjective on stalks. The original local socles have dimension at most $k$ by Lemma~\ref{minimal}, and the new ones have dimension one. Thus
\[
 \mathcal L_r=\bigcup_H C_H,\qquad
 C_H=\pi_r\big(\rho_r^{-1}(H)\big),
\]
where $H$ ranges over the irreducible components of $\QQ_r$ meeting $\QQ_r^{\le k}$. Each $C_H$ is closed and irreducible as the projective image of a Grassmann bundle over $H$.

Choose $q\in H\cap\QQ_r^{\le k}$ outside the other components. By Lemma~\ref{minimal} there is an $E$ for which $q$ is minimal. Lemma~\ref{meet} makes $q$ the least quotient for $E$, so $E\notin\mathcal L_{r-1}$ and $q$ is the only quotient of length $r$ spanning $E$. In particular, $E$ belongs to $C_H$ alone. This proves that the $C_H$ are precisely the components. Over the nonempty open set $C_H\setminus\mathcal L_{r-1}$ the fibers have dimension zero, whence
\begin{equation}\label{dimensions}
 \dim C_H=\dim H+k(r-k).
\end{equation}

\subsection{Infinitesimal uniqueness}

When $k=r$ and $\FF$ is a line bundle, the incidence projection
is the Hilbert scheme embedding of Catanese and G\"ottsche \cite{CG}.
For $k=1$ the corresponding closed embedding is studied by Choi,
Lacini, Park and Sheridan \cite[Theorem~3.9]{CLPS}. For smooth curves
Cools \cite[proof of Theorem~3.3]{Cools} computes the differential of
the projection under an independence assumption in length $2r$.
Here the length $2r-k+1$ suffices to control the tangent vectors to
the fibers.

\begin{Theorem}\label{closed}
Under \eqref{sep}, the restriction of $\pi_r$ over $G^\circ=G\setminus\mathcal L_{r-1}$ is a closed immersion. Its source is the open set $\BB_r^\circ$ of minimal pairs.
\end{Theorem}
\begin{proof}
By Lemma~\ref{meet}, the inverse image of $G^\circ$ is $\BB_r^\circ$ and every nonempty closed fiber consists set-theoretically of one point. The restriction $f$ is projective, so upper semicontinuity of fiber dimension rules out positive-dimensional fibers. Thus $f$ is proper with finite fibers, hence finite \cite[Tag 02LS]{Stacks}.

It remains to show that each nonempty closed fiber is reduced. Fix a closed pair $(q,E)$ with $K=\ker q$. A tangent vector to the fiber is represented by a flat quotient $\FF_R\twoheadrightarrow Q_R$ over $R=\kk[\epsilon]/(\epsilon^2)$ reducing to $q$, with $E\otimes R$ in its relative span. Restriction to $K$ takes values in $\epsilon Q_R\simeq Q$ by flatness. Denote the resulting map, its image and the length of the image by
\[
 \psi:K\longrightarrow Q,\qquad J=\im\psi,\qquad b=\ell(J).
\]
Let $D_\psi$ be the image of the composite $\ker(U\to H^0(Q))\to H^0(K)\xrightarrow{H^0(\psi)}H^0(Q)$. Each $\lambda\in E$ lifts to a functional on the direct image of $Q_R$ whose pullback to $U\otimes R$ is constant. Evaluating on $u\in\ker(U\to H^0(Q))$ gives $0=\epsilon\lambda(\psi(u))$. Hence
\begin{equation}\label{upper}
 D_\psi\subseteq E^\perp,\qquad \dim D_\psi\le r-k .
\end{equation}
On the other hand, $T=\FF/\ker\psi$ fits into the exact sequence $0\to J\to T\to Q\to0$. The image of $U$ in $H^0(T)$ maps onto $H^0(Q)$ with kernel $D_\psi\subseteq H^0(J)$. Since $\ell(T)=r+b$, condition \eqref{trunc} gives
\begin{equation}\label{lower}
 \dim D_\psi=\dim B(T)-r\ \ge\ \min\{b,r-k+1\}.
\end{equation}
Comparing \eqref{upper} and \eqref{lower} gives $b\le r-k$ and hence $D_\psi=H^0(J)$. This submodule lies in $E^\perp$, so minimality forces $J=0$. The deformation factors through $Q\otimes R$. The resulting surjection $Q\otimes R\to Q_R$ is an isomorphism by flatness and Nakayama's lemma applied to its kernel.

Each nonempty closed fiber is therefore local Artinian with zero tangent space, hence is $\Spec\kk$. The map $\OO_{G^\circ}\to f_*\OO_{\BB_r^\circ}$ is surjective on closed fibers. Its cokernel is coherent by finiteness and vanishes by Nakayama's lemma, proving that $f$ is a closed immersion.
\end{proof}

The relative Grassmannian now gives the local rings on the stratum
of least length $r$. For a related comparison of singularities in
concise secant varieties of Segre products, see the smooth equivalence
theorem of Jagie{\l}{\l}a and Jelisiejew \cite{JJ}.

\begin{Cor}\label{sing}
The reduced stratum $\mathcal L_r\setminus\mathcal L_{r-1}$ is isomorphic to $(\BB_r^\circ)_{\red}$. Its projection onto $(\QQ_r^{\le k})_{\red}$ is smooth and surjective. At a closed point $E$ with least quotient $q$ there is a noncanonical isomorphism
\[
 \widehat{\OO}_{\mathcal L_r,E}
 \simeq \widehat{\OO}_{(\QQ_r)_{\red},q}
             [[z_1,\ldots,z_{k(r-k)}]] .
\]
\end{Cor}
\begin{proof}
By \eqref{inc} the closed immersion of Theorem~\ref{closed} has the stated image after reduction. The projection is surjective by Lemma~\ref{minimal}. In an affine Grassmann chart over the reduced base it is an open restriction of the projection from affine $k(r-k)$-space. This proves smoothness and gives the displayed isomorphism after translating the fiber coordinates to vanish at $E$.
\end{proof}

\begin{proof}[Proof of Theorems \ref{mc} and \ref{md}]
For Theorem~\ref{mc} take $Y=P$, $\FF=\FF_A(d)$ and $U=A_d^\vee$. By \eqref{prolong} the evaluation of $W^\vee\otimes S_d$ factors through $U$. Since $d\ge m-1$, Lemma~\ref{growth} gives \eqref{sep}. Twisting preserves the Quot scheme, lengths and local socle dimensions. For Theorem~\ref{md} take $Y=X$, $\FF=\OO_X(1)$ and $U=(V')^\vee$. Tensoring with $\OO_X(-1)$ identifies quotients with structure sheaves of closed subschemes, also in flat families. Thus \eqref{inc} becomes the Hilbert scheme incidence. In each case the component description above and Theorem~\ref{closed} give the assertions.
\end{proof}

\section{Recovering the subtableau}\label{recognition}

To recover the least quotient from $E$ we apply the argument of Lemma~\ref{growth} to the dual module. Choose $h\in V$ nonvanishing on $\Supp Q$ and use its powers to trivialize all twists of $Q$. Put $M=H^0(Q)$. The affine coordinate ring $R=\kk[v/h:v\in V]$ acts on $M^\vee$
by transposition. For $E\subseteq M^\vee$ we have
\[
 (f\lambda)(m)=\lambda(fm),\qquad
 R_{\le j}E=\operatorname{span}\{f\lambda:f\in R,\ \deg f\le j,\ \lambda\in E\}.
\]
Thus $R_{\le0}E=E$ and $R_{\le j+1}E$ is obtained by adjoining to
$R_{\le j}E$ its products by the affine coordinates.

\begin{Lemma}\label{dual}
If $\ell(Q)=s$ and $E\subseteq M^\vee$ is a $k$-plane such that $E^\perp$ contains no nonzero submodule, then $R_{\le s-k}E=M^\vee$.
\end{Lemma}
\begin{proof}
The annihilator of $RE$ is the largest submodule contained in $E^\perp$, so $RE=M^\vee$. If two consecutive spaces $R_{\le j}E$ coincide, the earlier one is stable under all affine coordinates and therefore equals $RE$. Starting in dimension $k$, the filtration reaches dimension $s$ in at most $s-k$ steps.
\end{proof}

\begin{proof}[Proof of Theorem~\ref{mb}]
By Theorem~\ref{ma} and the projectivity of \eqref{inc}, an involutive subtableau of the required type contains $E$ if and only if $E\in\mathcal L_{r,k}^d(A)$. Suppose first that $E$ belongs to this locus. Let $Q$ be its least spanning quotient, of length $s$. On $B_d(Q)$, contraction by $f\in S_{d-r}$ corresponds under the trivializations above to the transpose of multiplication by $f/h^{d-r}$ on $M$, followed by the inclusion $M^\vee\simeq B_r(Q)\subseteq A_r$. As $f$ varies, these polynomials fill $R_{\le d-r}$. Since $d-r\ge r-k\ge s-k$, Lemmas~\ref{minimal} and~\ref{dual} give
\begin{equation}\label{recover}
 D=B_r(Q).
\end{equation}
Theorem~\ref{ma} now gives the dimension, characters and involutivity of $D$.

Conversely, suppose $D$ satisfies the three conditions of the theorem. Cartan's test and Theorem~\ref{ma} at order $r$ give $D=B_r(Q)$ for a quotient of length $s$. By the definition of $D$, every contraction of an element of $E$ to order $r$ lies in $D$. Consequently
$E\subseteq D^{(d-r)}=B_d(Q)$. Applying \eqref{recover} to the least quotient shows that it too has length $s$. It is a quotient of $Q$ and hence coincides with $Q$. By Theorem~\ref{ma} and Lemma~\ref{meet}, each other subtableau under consideration comes from a quotient surjecting onto $Q$. Dualizing on sections shows that it contains $B_d(Q)$.
\end{proof}

\begin{Cor}\label{family}
On the reduced locus where the least quotient has length $s\le r$, the spaces $B_d(Q)$ form an algebraic subbundle of $A_d\otimes\OO$, equivariant under changes of bases in $V$ and $W$.
\end{Cor}
\begin{proof}
By \eqref{recover} the contraction has constant rank $s$. Its image defines a morphism to $\mathcal T_{s,r}$ since the defining minors vanish on the reduced locus. Pulling back the universal quotient of Theorem~\ref{ma} and dualizing evaluation in degree $d$ gives the desired subbundle. Both operations commute with changes of bases.
\end{proof}

\subsection{Polarizations and multiplicities}

\begin{Example}\label{several}
For the full tableau $A=W\otimes V^\vee$, the symbol sheaf is $W^\vee\otimes\OO_P$. An $s$-plane $L\subset W$ gives a quotient $L^\vee\otimes\kk_{[\xi]}$ with $B_d=L\otimes\xi^d$ and socle dimension $s$. Every proper subspace comes from a shorter quotient. When $s=2$, any two distinct points of $\PP L$ span the same projective line of polarized tensors at $[\xi]$ in every degree. The jets thus determine $L$ without singling out a pair of generators.
\end{Example}

\begin{Example}\label{nil}
For the system \eqref{pencil}, the symbol relations on the chart of $\partial_t$ are $z\alpha=N^\vee\alpha$ for $\alpha\in W^\vee$, where $z=\partial_x/\partial_t$. The fiber at infinity vanishes. Thus the symbol module is $W^\vee$ with $z$ acting by $N^\vee$, and its quotients correspond by duality to $N$-invariant subspaces of $W$. Let $d\ge2r-k$ and $E\in\mathcal L_{r,k}^d(A)$. If $E_0$ is the evaluation of $E$ on $(\partial_t)^d$, then \eqref{recover} identifies the smallest $N$-invariant subspace containing $E_0$ with
\[
 E_0+NE_0+\cdots+N^{d-r}E_0 .
\]
For two nilpotent Jordan blocks of sizes $a,b$, put $r=a+b$. Taking one cyclic vector from each block recovers both blocks as soon as $d-r\ge\max(a,b)-1$. A single vector generates a space of dimension at most $\max(a,b)$, in agreement with the socle dimension two.
\end{Example}

\begin{Example}[Two jets at a nonreduced characteristic]\label{triple}
Take $W=\CC^3$ and let $E_{ij}$ denote the matrix units. Consider the system
\[
 \partial_xu=E_{12}\partial_t u,\qquad
 \partial_yu=E_{13}\partial_t u .
\]
All products of two of these matrices vanish. The only characteristic direction is $[dt]$, with polarization line $\CC e_1$. On the chart of $\partial_t$ the two coordinates $z_1=\partial_x/\partial_t$ and $z_2=\partial_y/\partial_t$ send the generator $e_1^\vee$ of the symbol module to $e_2^\vee$ and $e_3^\vee$, respectively. Hence the characteristic algebra is $\CC[z_1,z_2]/(z_1,z_2)^2$, of length three and socle dimension two.

Take $(r,k,d)=(3,2,4)$. Using normalized symmetric products, let $E$ be spanned by
\[
 b_2=e_2\,dt^4+4e_1\,dt^3 dx,\qquad
 b_3=e_3\,dt^4+4e_1\,dt^3 dy .
\]
Contraction by $\partial_t$ gives two tensors with leading coefficients $e_2,e_3$. Contracting $b_2$ by $\partial_x$ gives $e_1\,dt^3$, completing a basis of the third symbol. The integral graphs are
\[
 u(t,x,y)=\big(f_1(t)+xf'_2(t)+yf'_3(t),\,f_2(t),\,f_3(t)\big).
\]
Although the polarization space is a line, the two-dimensional socle prevents a single jet from recovering the full symbol.
\end{Example}

\section{Integral manifolds and Cauchy data}\label{analytic}

Let $A$ be a constant tableau over $\CC$. We work locally with holomorphic
integral graphs and choose coordinates $y=(t,x_1,\ldots,x_{n-1})$ so that
$h=\partial_t$ and $e_i=\partial_i=\partial_{x_i}$. We prescribe
the highest derivative along the $t$-axis. We use $b$ or $b_d$ for the
field $D^du$ and $u_j$ for the jet coordinate whose value on an
integral graph is $D^ju$. The exterior derivative is denoted by
$d_{\mathrm{ext}}$ to distinguish it from the order $d$.

Regard a field $b$ of $W$-valued symmetric tensors of order $d$ as a
one-form with values in symmetric tensors of order $d-1$. The condition
that this form be closed is
\begin{equation}\label{curl}
 \iota_v\partial_w b=\iota_w\partial_v b\qquad(v,w\in V\text{ constant}).
\end{equation}
We call the equations for $(v,w)=(h,e_i)$ \emph{mixed} and those for
$(v,w)=(e_i,e_j)$ \emph{transverse}. Together they are equivalent
to the local existence of $u$ with $b=D^du$.
Indeed, a primitive of $b$ is a symmetric tensor of order $d-1$.
If $d>1$, its derivative is symmetric in all $d$ slots, so the primitive
is itself closed as a tensor-valued one-form. Repeating the argument
gives $u$.

\begin{Prop}\label{integral}
Let $B=B_d(Q)$ be a fixed involutive subtableau with $\iota_h|_B$ injective. Put
$M_i=M_{e_i}$ as in \eqref{comm1}. For $B$-valued fields, \eqref{curl}
is equivalent to
\begin{equation}\label{transport}
 \partial_i b=M_i\partial_t b,\qquad 1\le i<n.
\end{equation}
Each holomorphic germ $g(t)$ with values in $B$ determines a unique
solution with $b(t,0)=g(t)$. For the integral graphs satisfying $Du\in A$
and $D^du=b$, the jets $D^ju(0)\in A_j$ may be prescribed independently
for $0\le j<d$.
\end{Prop}
\begin{proof}
By \eqref{comm1}, the equation for $h,e_i$ reads
$\iota_h(\partial_i b-M_i\partial_t b)=0$. Injectivity gives
\eqref{transport}. Conversely, for a solution of \eqref{transport},
$\iota_{e_j}\partial_i b=\iota_h M_j M_i\partial_t b$ is symmetric in
$i,j$ by \eqref{comm2}. Successive differentiation in the $x_i$ now
determines the Taylor series
\begin{equation}\label{series}
 b(t,x)=\sum_{\alpha\in\mathbb N^{n-1}}
 \frac{x^\alpha}{\alpha!}M_1^{\alpha_1}\cdots M_{n-1}^{\alpha_{n-1}}
 g^{(|\alpha|)}(t).
\end{equation}
Here $|\alpha|=\sum_i\alpha_i$, $\alpha!=\prod_i\alpha_i!$ and
$x^\alpha=\prod_i x_i^{\alpha_i}$, with all $\alpha_i\ge0$.
By Cauchy's estimates the series converges whenever
$\sum_i |x_i|\|M_i\|$ is smaller than the radius of a disc about $t$
on which $g$ is holomorphic. It solves \eqref{transport} term by term.

Integrate $b$ and choose the Taylor polynomial of $u$ through degree
$d-1$ to give the prescribed jets. By \eqref{prolong}, all derivatives
of order $d-1$ of the class of $Du$ modulo $A$ vanish. The lower Taylor
coefficients of this class vanish by our choice of jets. Thus $Du\in A$.
\end{proof}

In his construction of calibrated embeddings, Bryant \cite{Bryant00}
uses polar spaces to extend an integral manifold one dimension at a
time. Here the polar equations along the initial curve determine the
entire integral $n$-plane. Indeed, fix the tangent vector projecting
to $h$. For a lift of $e_i$, the contact forms prescribe the derivatives
of all lower jets, and the polar equation
$\iota_h\partial_i b=\iota_{e_i}\partial_t b$ determines the last
component $\partial_i b$ uniquely in $B$. Commutation ensures that
these lifts, together with the initial vector, span an integral element.

On a joint generalized eigenspace write $M_i=\lambda_i\id+N_i$ and let
$g$ denote the corresponding component of the initial data. Collecting
the terms in \eqref{series} with the same number of nilpotent factors gives
\[
 b(t,x)=\sum_{j\ge0}\frac{(\sum_i x_iN_i)^j}{j!}
 g^{(j)}\left(t+\sum_i\lambda_i x_i\right).
\]
The sum is finite, since the $N_i$ commute and each is nilpotent.
Here $N_i$ is dual to multiplication by $z_i-\lambda_i$ on the local
summand of $Q$ at the characteristic point, with $z_i=e_i/h$.
Thus the powers of the maximal ideal determine how many derivatives
of the data can occur.

\subsection{Torsion of a varying subtableau}

For a linear Pfaffian system, involutivity requires both an
involutive tableau and vanishing torsion
\cite[Chapter~IV, Theorem~5.16]{BCGGG}. In a moving frame the
derivatives of the frame contribute to the torsion. Landsberg
computes these terms for first-order systems defining minimal submanifolds
\cite{LandMinimal}. His lectures \cite{Landsberg} develop the
projective moving frame calculation used by Landsberg and Robles
\cite{LR} in their study of rigidity. Here the derivatives of a
frame for the subtableau enter only the last contact equation.

Now let $B(y)\subset A_d$ vary holomorphically in $\mathcal T_{s,d}$,
with $d\ge s$ and $\iota_h$ injective on each fiber. For example,
Corollary~\ref{family} gives such a family from a holomorphic field
$E(y)$ in a stratum where the least quotient has length $s$. Choose a local
frame $\mathsf{P}(y):\CC^s\to A_d$ with image $B(y)$ and write
$b(y)=\mathsf{P}(y)a(y)$. In this frame $M_i$ denotes the matrix of
$M_{e_i}$ in \eqref{comm1}. Put
\[
 \mathsf{P}_0=\iota_h\mathsf{P},\qquad \mathsf{P}_i=\iota_{e_i}\mathsf{P}=\mathsf{P}_0M_i\qquad(1\le i<n).
\]
The subscripts on $\mathsf{P}$ indicate contraction of each column.
For example, $\mathsf{P}_i$ takes values in $\Hom(\CC^s,A_{d-1})$, whereas
$\partial_i\mathsf{P}$ differentiates the frame and takes values in
$\Hom(\CC^s,A_d)$.

Bryant, Griffiths and Grossman \cite[\S4.3]{BGG} describe the
successive prolongations of the contact system on jet spaces.
At order $d$ we restrict this system to $u_d=\mathsf{P}(y)a$.
Its generators are
\[
 du_j-u_{j+1}(dy),\qquad 0\le j<d,\qquad u_j\in A_j,
\]
where $u_{j+1}(dy)$ denotes contraction in one slot. Modulo the contact
forms, the exterior derivatives for $j<d-1$ vanish by symmetry.
The last exterior derivative gives \eqref{curl} for $b=\mathsf{P}(y)a$.
Following the treatment of torsion in linear Pfaffian systems by Ivey
and Landsberg \cite[\S\S6.5--6.6]{IL}, we first absorb the terms
involving derivatives of the frame in the equations for $h,e_i$.

\begin{Theorem}\label{torsion}
Arbitrary holomorphic data $a(t,x^0)$ along each nearby line $x=x^0$
extend uniquely to a solution of \eqref{curl} with $b=\mathsf{P}(y)a$ if and only if
there exist holomorphic $s\times s$ matrices $C_i$ satisfying
\begin{align}
 \partial_t \mathsf{P}_i-\partial_i\mathsf{P}_0&=\mathsf{P}_0C_i,\label{torsion1}\\
 \partial_i \mathsf{P}_j-\partial_j \mathsf{P}_i+\mathsf{P}_jC_i-\mathsf{P}_iC_j&=0\label{torsion2}
\end{align}
for all $i,j$. For $d>s$, \eqref{torsion1} alone suffices.
The lower jets are free as in Proposition~\ref{integral}.
\end{Theorem}
\begin{proof}
The mixed equations read
\[
 \mathsf{P}_0(\partial_i a-M_i\partial_t a)=(\partial_t\mathsf{P}_i-\partial_i\mathsf{P}_0)a.
\]
Since the initial line may pass through any nearby point, the value of
$a$ there is arbitrary. Thus every column of $\partial_t \mathsf{P}_i-\partial_i\mathsf{P}_0$
lies in $\im \mathsf{P}_0$. This gives \eqref{torsion1} with unique holomorphic
$C_i$, since $\mathsf{P}_0$ is a subbundle injection. The mixed equations become
$L_i a=0$ for
\[
 L_i=\partial_i-M_i\partial_t-C_i.
\]
Denote the left side of \eqref{torsion2} by $R_{ij}$. Substituting for
$\partial_i a$ and $\partial_j a$ in the transverse equations leaves
$R_{ij}a=0$, as the coefficient $\mathsf{P}_jM_i-\mathsf{P}_iM_j$ of $\partial_t a$
vanishes. Again $a$ is arbitrary at the point, whence $R_{ij}=0$.

We show that the transverse equations impose no further condition when
$d>s$. Assume \eqref{torsion1} and substitute
\[
 \partial_i\mathsf{P}_0=(\partial_t\mathsf{P}_0)M_i+\mathsf{P}_0(\partial_tM_i-C_i)
\]
in the expression for $R_{ij}$, using $\mathsf{P}_j=\mathsf{P}_0M_j$. The terms in
$\partial_t\mathsf{P}_0$ cancel by commutativity, so $\im R_{ij}\subseteq\im \mathsf{P}_0$.
By symmetry and \eqref{torsion1},
\begin{align*}
 \iota_hR_{ij}
 &=\iota_{e_j}(\partial_i\mathsf{P}_0+\mathsf{P}_0C_i)
    -\iota_{e_i}(\partial_j\mathsf{P}_0+\mathsf{P}_0C_j)\\
 &=\partial_t(\iota_{e_j}\mathsf{P}_i-\iota_{e_i}\mathsf{P}_j)=0 .
\end{align*}
To conclude, write the fiber as $B_d(Q)$ by Theorem~\ref{ma}.
By Lemma~\ref{growth}, evaluation is surjective in degrees $d-1$ and $d$.
Thus the injective contraction by $h$ is dual to an isomorphism
$H^0(Q(d-1))\to H^0(Q(d))$. In particular $h$ is nonzero on $\Supp Q$
and $\im \mathsf{P}_0=B_{d-1}(Q)$. This is where $d>s$ enters. Since
$d-2\ge s-1$, evaluation is surjective also in degree $d-2$, so
$\iota_h$ is injective on $\im \mathsf{P}_0$. Hence $R_{ij}=0$.

For sufficiency, assume \eqref{torsion1} and \eqref{torsion2}. We can
read off the commutators of the $L_i$ from the exterior derivative of
the tensor-valued one-form
\[
 \theta=\mathsf{P}_0a\,dt+\sum_i\mathsf{P}_i a\,dx_i
\]
for an arbitrary holomorphic column $a$. In coordinate components,
\[
 (d_{\mathrm{ext}}\theta)_{i0}=\mathsf{P}_0L_i a,\qquad
 (d_{\mathrm{ext}}\theta)_{ij}=\mathsf{P}_jL_i a-\mathsf{P}_iL_j a.
\]
Differentiating once more and using \eqref{torsion1} gives
\begin{align*}
 0=(d_{\mathrm{ext}}^2\theta)_{ij0}
 &=\partial_i(\mathsf{P}_0L_j a)-\partial_j(\mathsf{P}_0L_i a)
   +\partial_t(\mathsf{P}_jL_i a-\mathsf{P}_iL_j a)\\
 &=\mathsf{P}_0[L_i,L_j]a .
\end{align*}
Injectivity of $\mathsf{P}_0$ gives $[L_i,L_j]=0$.

Starting with the prescribed data on $x=x^0$, solve $L_j a=0$ in
$x_j$ for $j=1,\ldots,n-1$, keeping $x_k=x_k^0$ for $k>j$. At each
step the coefficient of $\partial_j$ is the identity, so the
Cauchy--Kowalevski theorem gives a unique holomorphic germ. For $i<j$,
commutativity gives $L_j(L_i a)=0$ and $L_i a$ vanishes on
$x_j=x_j^0$ by induction. Uniqueness preserves all the earlier
equations. The resulting field satisfies \eqref{curl}, and the
integration in Proposition~\ref{integral} gives the lower jets.
\end{proof}

The class of $\partial_t\mathsf{P}_i-\partial_i\mathsf{P}_0$ modulo $\im \mathsf{P}_0$ is the
mixed torsion. Once it vanishes, $R_{ij}$ is the remaining torsion.
These conditions are independent of the frame. Under $\mathsf{P}\mapsto \mathsf{P}G$
the mixed torsion is multiplied on the right by $G$, and after
absorption $M_i\mapsto G^{-1}M_iG$, $L_i\mapsto G^{-1}L_iG$ and
$R_{ij}\mapsto R_{ij}G$.

\subsection{Transport of the finite quotient}\label{transportsection}

For $d>s$ the mixed torsion determines how the subtableau must vary
away from $x=0$ if all Cauchy data are to extend. To see this, we
pass to the relations of the quotient. On the chart $z_i=e_i/h$, write
$q_y:W^\vee\otimes\OO\twoheadrightarrow Q_y$ for the composite
quotient on the fiber over $y$. We keep the notation $\mathcal K$
for the kernel on the product. A superscript $0$ denotes restriction
to the initial line $x=0$, so $q_t^0=q_{(t,0)}$ and
$Q_t^0=Q_{(t,0)}$. The initial fiber at the origin is $Q_0=Q_{(0,0)}$.
Near its support set
\begin{equation}\label{mapPhi}
 \Phi(t,x,z)=(t+x\cdot z,z),\qquad
 X_i=\partial_i-z_i\partial_t,\qquad x\cdot z=\sum_i x_i z_i .
\end{equation}
The $X_i$ span the tangent spaces to the fibers of $\Phi$. Invariance
of the relations along these fibers will give the transport formula
of Theorem~\ref{me}.

\begin{Theorem}\label{quotflow}
For $d>s$ the following conditions are equivalent.
\begin{enumerate}
\item Arbitrary holomorphic data on each nearby line $x=x^0$ extend
uniquely to a field in $B_d(Q_y)$ satisfying \eqref{curl}.
\item $X_i\mathcal K\subseteq\mathcal K$ for every $i$.
\item $\mathcal K$ is generated by the pullbacks of $\mathcal K^0$
under $\Phi$.
\end{enumerate}
Every initial holomorphic family of length-$s$ quotients of $\FF_A$
supported in the chart extends by this rule to a unique germ,
independent of $d>s$.
\end{Theorem}
\begin{proof}
Trivialize all twists by $h$. By Lemma~\ref{growth}, evaluation on
$W^\vee$-valued polynomials of degree at most $d-1$ is onto $H^0(Q_y)$.
In the pairing with $A_{d-1}$ a polynomial $g(z)$ of degree at most
$d-1$ represents the tensor $h^{d-1}g(e_1/h,\ldots,e_{n-1}/h)$.
The kernel is $(\im \mathsf{P}_0)^\perp$, since
$\im \mathsf{P}_0=B_{d-1}(Q_y)$.
For a constant column $a$, let $\lambda_a\in H^0(Q_y)^\vee$ correspond
to $\mathsf{P}_0a$. Then $\mathsf{P}_i a$ corresponds to the transpose of multiplication
by $z_i$ applied to $\lambda_a$. For a local section $g$ of this kernel,
differentiate the two identities
$\langle \mathsf{P}_0a,g\rangle=\langle \mathsf{P}_i a,g\rangle=0$ to find
\begin{align}
 \langle(\partial_t\mathsf{P}_i-\partial_i\mathsf{P}_0)a,g\rangle
 &=\langle \mathsf{P}_0a,\partial_i g\rangle-\langle \mathsf{P}_i a,\partial_t g\rangle
 \notag\\
 &=\lambda_a\big(q_y(X_i g)\big).\label{transpose}
\end{align}

Here the bound $d-1\ge s$ ensures that the polynomial relations just
used generate the entire analytic kernel $\mathcal K$. Indeed, by
Lemma~\ref{growth} we can choose $W^\vee$-valued polynomials
$g_1,\ldots,g_s$ of degrees at most $s-1$ whose images form a local
basis of the direct image of the quotient. Express the constant
generators of $W^\vee$ and the $z_i g_j$ in this basis. The resulting
relations have degree at most $s$, and repeated multiplication by the
$z_i$ reduces every polynomial modulo them to a linear combination of
the $g_j$. Independence in the quotient makes the expression unique.

On each fiber these relations give the same presentation for holomorphic
germs, since on each local Artin factor a germ acts by its finite Taylor
expansion. The analytic sheaf presented by the relations therefore
surjects onto the given quotient and the map is an isomorphism on
every fiber. Since the target is flat over the base, the kernel
restricts to the kernel of the map on each fiber. It therefore vanishes
by Nakayama's lemma.

As $a$ varies, the $\lambda_a$ exhaust $H^0(Q_y)^\vee$. Hence
\eqref{transpose} says that the mixed torsion vanishes precisely when
$X_i$ carries each of these polynomial relations into $\mathcal K$.
By the Leibniz rule this is condition~2, so Theorem~\ref{torsion}
proves the equivalence of conditions~1 and~2.

It remains to integrate the equations for $\mathcal K$. In coordinates
$(\tau,x,z)$ with $\tau=t+x\cdot z$, the $X_i$ become the coordinate
derivatives in $x$.
For a matrix $G$ of local column generators of $\mathcal K$, condition~2
gives $\partial_{x_i}G=GH_i$ with $H_i$ holomorphic. Solving along
successive coordinate lines expresses $G$ as $G(\tau,0,z)$ times an
invertible matrix. This proves condition~3. Conversely, $X_i$ annihilates
each pulled-back generator.

Given $q^0$, the pullback by $\Phi$ is still a quotient of $\FF_A$,
since the relations of $\FF_A$ depend only on $z$. We check that it is
finite and flat of length $s$ over $(t,x)$. Choose disjoint relatively
compact neighborhoods of the initial support points in the chart.
After shrinking the base, the support misses their boundaries, so its
projection to the base is proper. The fibers are compact analytic subsets
of the affine chart, hence finite.

In the coordinates $(\tau,x,z)$ the pullback is a product with the
$x$-space, so $x_1,\ldots,x_{n-1}$ form a regular sequence on the pullback
along $x=0$. Exactness of finite pushforward gives the same regular
sequence on the direct image at the origin. Modulo these parameters the
direct image is the original free module of rank $s$ on the $t$-line.
Lift a basis to obtain a surjection from a free module of rank $s$ by
Nakayama's lemma. Since the first Koszul homology of the regular sequence
vanishes, reduction modulo the parameters is exact on this presentation.
The kernel therefore vanishes by a second application of Nakayama's lemma.
This proves flatness and constancy of the length. Condition~3 gives
uniqueness, and the pullback is independent of $d$.
\end{proof}

Together with the freedom of the lower jets in Theorem~\ref{torsion},
this proves Theorem~\ref{me}. The pullback also gives a formula for
the highest derivative field, valid down to order $s$.

\begin{Cor}\label{jetflow}
Let $\lambda_t\in H^0(Q_t^0)^\vee$ vary holomorphically on the initial
line. For the family constructed by pullback and $d\ge s$, the unique
solution with these initial data satisfies
\begin{equation}\label{momflow}
 \langle b_d(t,x),g^{[d]}\rangle
  =\sum_{\alpha\in\mathbb N^{n-1}}\frac{x^\alpha}{\alpha!}
    \partial_t^{|\alpha|}\big[\lambda_t(q_t^0(z^\alpha g))\big],
\end{equation}
where $g$ is any $W^\vee$-valued polynomial of degree at most $d$ and
$g^{[d]}=h^d g(e_1/h,\ldots,e_{n-1}/h)\in W^\vee\otimes S_d$ is
its homogenization.
\end{Cor}
\begin{proof}
Use the same initial functional in every order $m>s$. After
trivialization by $h$, contraction by $h$ preserves the functional,
and it commutes with differentiation. Uniqueness in Theorem~\ref{quotflow}
therefore gives $\iota_h b_{m+1}=b_m$. Define $b_s$ by this identity
as well. At order $s$ the mixed equations still determine each
successive derivative in the $x_i$ by injectivity of $\mathsf{P}_0$, proving
uniqueness. By \eqref{curl},
\[
 \partial_i b_m=\partial_t\iota_{e_i}b_{m+1}\qquad(m\ge s).
\]
In the pairing, contraction by $e_i$ is dual to multiplication by $z_i$.
Iterating the identity at $x=0$ gives the coefficients in
\eqref{momflow}, which is the Taylor series of the holomorphic field
$b_d$.
\end{proof}

The proof gives a useful refinement at order $s$. Recall that $h_Q(j)$
is the rank of evaluation in degree $j$, here with $U=W^\vee$.

\begin{Cor}\label{early}
Theorem~\ref{me} holds for $d=s\ge2$ if $h_{Q_0}(s-2)=s$ at the
base point. In particular, it holds if the image of
$W^\vee\to H^0(Q_0)$ has dimension at least two.
\end{Cor}
\begin{proof}
Surjectivity persists near the base point. After trivializing by $h$,
we can thus choose the basis $g_1,\ldots,g_s$ in the proof of
Theorem~\ref{quotflow} in degrees at most $s-2$. The relations obtained
by expressing the constants and the $z_i g_j$ in this basis have degree
at most $s-1$. Hence \eqref{transpose} still tests invariance of the
entire kernel. The same surjectivity makes
$\iota_h:B_{s-1}(Q_y)\to B_{s-2}(Q_y)$ injective. Since
$\im R_{ij}\subseteq B_{s-1}(Q_y)$ and $\iota_h R_{ij}=0$ under
\eqref{torsion1}, the transverse equations follow as in
Theorem~\ref{torsion}. The pullback construction preserves the initial
fiber, so the argument applies to the extended family as well.
The last assertion follows from Lemma~\ref{growth} with $j=0$.
\end{proof}

The exceptional fibers have a concrete description in the affine
coordinates $z_i$.

\begin{Prop}\label{line}
Let $d=s\ge2$. At the base point $h_{Q_0}(s-2)<s$ if and only if
the constants $W^\vee$ have one-dimensional image in $H^0(Q_0)$
and $Q_0$ is the structure sheaf of a length-$s$ scheme on an affine
line, as a module on the chart.

In this case choose $\alpha\in W^\vee$ with nonzero image and
$e\in V$ such that $z=e/h$ restricts to a coordinate on the line.
Under the mixed equations \eqref{torsion1}, the transverse equations
at the point are equivalent to
\begin{equation}\label{onecomponent}
         \alpha\big((R_{ij}a)(e,\ldots,e)\big)=0
         \qquad\text{for all }i,j\text{ and }a\in\CC^s .
\end{equation}
\end{Prop}
\begin{proof}
If evaluation fails to be onto, Lemma~\ref{growth} forces
$h_{Q_0}(j)=j+1$ for $0\le j\le s-1$. In particular all the
constants are multiples of the image of $\alpha$, so this image
generates the module. The kernel of the resulting map from the
coordinate ring is an ideal. Since $h_{Q_0}(1)=2$, the affine linear
forms in this ideal cut out a line. On the line the quotient is
$\CC[z]/(F)$ for a monic polynomial $F$ of degree $s$. Conversely,
for such a quotient with one independent constant, the images of
$\alpha,\alpha z,\ldots,\alpha z^j$ form a basis in degree $j$
for $0\le j\le s-1$, after division by the appropriate power of $h$.

Under \eqref{torsion1} the calculation in Theorem~\ref{torsion}
puts $R_{ij}a$ in $B_{s-1}(Q_0)$ and gives $\iota_hR_{ij}a=0$.
As a functional it therefore vanishes on
$\alpha,\ldots,\alpha z^{s-2}$. Its value on $\alpha z^{s-1}$
is exactly the left side of \eqref{onecomponent}.
\end{proof}

At $d=s=1$ the scalar line spanned by $dt+t\,dx$ gives $\partial_x a=t\partial_t a+a$, with solution
$a=e^xg(te^x)$. The initial function $g$ is arbitrary, although transport fails
since $(\partial_x-z\partial_t)(z-t)=z\notin(z-t)$.

\subsection{Distinct characteristic directions}
Suppose the columns of $\mathsf{P}$ are $w_\alpha\otimes\theta_\alpha^d$,
$1\le\alpha\le s$, with $w_\alpha\otimes\theta_\alpha\in A$ and
$\theta_\alpha=dt+\sum_i\lambda_{i\alpha}\,dx_i$ pairwise distinct.
Normalize each holomorphic $w_\alpha$ locally by a fixed linear functional
taking value one on it.

\begin{Cor}\label{phases}
For $d>s$ arbitrary holomorphic Cauchy data extend precisely when
\begin{equation}\label{waves}
 (\partial_i-\lambda_{i\alpha}\partial_t)\lambda_{j\alpha}=0,\qquad
 (\partial_i-\lambda_{i\alpha}\partial_t)w_\alpha=0
 \qquad\text{for all }i,j,\alpha.
\end{equation}
Put $f_{i\alpha}(t)=\lambda_{i\alpha}(t,0)$ and define $T_\alpha$ near
$x=0$ by $T_\alpha=t+\sum_i x_i f_{i\alpha}(T_\alpha)$.
Then $\lambda_{i\alpha}=f_{i\alpha}(T_\alpha)$ and
$w_\alpha=w_\alpha(T_\alpha,0)$. The solution with initial amplitudes
$g_\alpha(t)$ is
\[
 b=\sum_{\alpha=1}^s g_\alpha(T_\alpha)(\partial_tT_\alpha)
 w_\alpha\otimes\theta_\alpha^d .
\]
\end{Cor}
\begin{proof}
Work near one support point and suppress $\alpha$. The kernel consists
of sections $g$ with $\langle w,g(y,\lambda(y))\rangle=0$.
Apply $X_i$ to $(z_j-\lambda_j)$ times the normalizing covector.
Invariance of the kernel forces $D_i\lambda_j=0$, where
$D_i=\partial_i-\lambda_i\partial_t$. Thus $X_i$ is tangent to the
graph of $\lambda$. Differentiating the pairing along that graph gives
\[
 \langle w,(X_i g)(y,\lambda(y))\rangle
 =-\langle D_i w,g(y,\lambda(y))\rangle.
\]
The possible values of $g$ along the graph fill the annihilator of $w$.
Thus invariance is equivalent, once $D_i\lambda_j=0$, to $D_iw$ being
proportional to $w$. The normalization forces the factor to vanish.
Theorem~\ref{quotflow} now gives \eqref{waves}.

The equations $D_i\lambda_j=0$ imply that the $D_i$ commute. Both
$\lambda$ and $w$ are constant on each leaf, so the leaf through
$(T,0)$ has equation $t=T-\sum_i x_i f_i(T)$. The implicit function
theorem determines $T$ near $x=0$, and differentiation gives
$d_{\mathrm{ext}}T=(\partial_t T)\theta$. Hence each summand in the
formula for $b$, viewed as a tensor-valued one-form, is a function of
$T$ times $d_{\mathrm{ext}}T$. It is closed, and $\partial_tT=1$ on
$x=0$ gives the prescribed initial value.
\end{proof}

\begin{Example}\label{failure}
For the full scalar tableau in two variables let $d\ge2$ and
$\mathsf{P}(t,x)=(dt+(1+t)\,dx)^d$. This line passes Cartan's test everywhere,
with a reduced quotient of length one. At the origin
\[
 \partial_t \mathsf{P}_x-\partial_x \mathsf{P}_0
 =\mathsf{P}_0+(d-1)(dt+dx)^{d-2}dx\notin\im \mathsf{P}_0 .
\]
By continuity the mixed torsion remains nonzero near the origin.
The mixed equation therefore forces $a=0$ there.
\end{Example}

\begin{Example}[The endpoint $d=s$]\label{endpoint}
For the full scalar tableau in three variables take $s=d=2$ and
$\mathsf{P}=\big((dt+y\,dx)^2,(dt+dx)^2\big)$ near the origin.
The image of $\mathsf{P}_0$ is the fixed plane spanned by $dt,dx$, so
\eqref{torsion1} holds. Here $\mathsf{P}_y=0$, $\mathsf{P}_x=(y(dt+y\,dx),dt+dx)$.
In the standard basis $f_1,f_2$ of $\CC^2$ we have at the origin
$C_y f_1=f_1-f_2$, giving the nonzero transverse torsion
\[
 R_{yx}f_1=(\partial_y \mathsf{P}_x)f_1+\mathsf{P}_x C_y f_1=dt-(dt+dx)=-dx.
\]
\end{Example}

\subsection{A moving multiple characteristic}

For the full scalar tableau in two variables, take the initial ideal
generated by $(z-f(\tau))^s$ for a holomorphic germ $f$. Write
\[
 T=t+xf(T),\qquad \lambda=f(T),\qquad J=\partial_t T=(1-xf'(T))^{-1}.
\]
The function $z-f(t+xz)$ has a simple zero at $\lambda$, so the
transported ideal is generated locally by $(z-\lambda)^s$. For
$p(z)=(dt+z\,dx)^d$ and $d\ge s$ the tableau is spanned by
$p(\lambda),p'(\lambda),\ldots,p^{(s-1)}(\lambda)$.

To obtain the solutions, vary the initial direction by a constant
$\epsilon$ and solve
\[
 T_\epsilon=t+x\lambda_\epsilon,\qquad
 \lambda_\epsilon=f(T_\epsilon)+\epsilon .
\]
As $g_0,\ldots,g_{s-1}$ range over holomorphic germs, all solutions
are given by
\begin{equation}\label{multiplicity}
 b_d=\left.\sum_{j=0}^{s-1}\frac{1}{j!}\partial_\epsilon^j
 \big[(\partial_tT_\epsilon)g_j(T_\epsilon)p(\lambda_\epsilon)\big]
 \right|_{\epsilon=0}.
\end{equation}
The tensor in brackets is closed as a tensor-valued one-form since
$d_{\mathrm{ext}}T_\epsilon=(\partial_tT_\epsilon)(dt+\lambda_\epsilon\,dx)$.
Differentiation in $\epsilon$ preserves \eqref{curl} and introduces
derivatives of $p$ only through order $j$. At $x=0$ the data are
$\sum_{j=0}^{s-1}g_j(t)p^{(j)}(f(t))/j!$, so all data occur.
Corollary~\ref{jetflow} gives uniqueness.

For a double characteristic, $\partial_\epsilon T_\epsilon|_0=xJ$
and $\partial_\epsilon\lambda_\epsilon|_0=J$. Hence
\[
 b_d=\big[Jg_0(T)+x\partial_t(Jg_1(T))\big]p(\lambda)
             +J^2g_1(T)p'(\lambda).
\]
For $f(\tau)=\tau$, the first coefficient becomes
$Jg_0(T)+xJ^2g_1'(T)$ with $J=(1-x)^{-1}$. The derivative of $g_1$
comes from multiplication by the nilpotent $z-\lambda$ in the local
algebra of the double point.

\section{Characteristic schemes and degree bounds}\label{degrees}

\subsection{One polarization at each characteristic}

A one-dimensional polarization space can occur at a multiple
characteristic. For the involutive prolongation of the equations
for isometric embedding of a surface in Euclidean three-space,
Bryant et al.\ \cite[Chapter~V, Example~3.5]{BCGGG} compute two
distinct complex characteristics where the Gaussian curvature is
nonzero. At a parabolic point they coalesce, and the symbol still
has a one-dimensional kernel.

Suppose every nonzero fiber of $\FF_A$ is one-dimensional.
The \emph{characteristic scheme} $i:X\hookrightarrow P$ is defined
here by the zeroth Fitting ideal of $\FF_A$, generated by the minors
of size $\dim W$ in \eqref{symbol}. Its underlying set is the
characteristic variety. Near each point of $X$ we can split off an identity block of size $\dim W-1$ from \eqref{symbol}. The entries of the remaining row generate both the annihilator and the zeroth Fitting ideal. Hence $\FF_A=i_*L$ for a line bundle $L$ on $X$.

The quotient $W^\vee\otimes\OO_X\twoheadrightarrow L$ defines the
polarization map $X\to\PP W$ sending $[\xi]$ to the line $[w_\xi]$
with $w_\xi\otimes\xi\in A$. Its graph, followed by the degree-$d$ Veronese map in the covector factor and the Segre embedding, gives
\begin{equation}\label{char}
 X\hookrightarrow\PP A_d,\qquad [\xi]\longmapsto[w_\xi\otimes\xi^d],\qquad d\ge1.
\end{equation}
Indeed, the relations in $A^\perp$ vanish on the graph by \eqref{symbol}. The linear series $W^\vee\otimes S_d$ thus factors through $A_d^\vee$ and has line bundle $L(d)$. Under $\Quot^s(\FF_A)=\Hilb^s(X)$, the space $B_d(Q)$ is the span of the corresponding subscheme in \eqref{char}. Consequently $\mathcal L_{r,k}^d(A)$ is precisely the Grassmann cactus variety of this embedding.

Conversely, every projective scheme occurs in this way after a sufficiently high Veronese reembedding.

\begin{Prop}\label{realize}
Let $X\subset\PP(V^\vee)$ be a nonempty closed subscheme with homogeneous ideal $I$ and coordinate ring $R=S/I$. For all sufficiently large $a$, the tableau defined by dual multiplication
\[
 W=R_a^\vee,\qquad A=R_{a+1}^\vee\subset W\otimes V^\vee
\]
is involutive, with $\FF_A=i_*\OO_X(a)$ and $A_d=R_{a+d}^\vee$. Its characteristic embedding \eqref{char} is $\nu_{a+d}|_X$.
\end{Prop}
\begin{proof}
Choose $a\ge1$ so that $I$ is generated in degrees at most $a$. Tensors in $W\otimes S_d^\vee$ are symmetric separately in the first $a$ and last $d$ slots. Condition \eqref{prolong} imposes symmetry in the first $a+1$ slots, hence in all slots. The remaining relations impose vanishing on $I_{a+1}S_{d-1}=I_{a+d}$. Thus $A_d=R_{a+d}^\vee$. Dually, multiplication identifies the graded module presented by $R_a$ and the linear relations $A^\perp$ with $\bigoplus_{d\ge0} R_{a+d}$. Sheafifying gives $i_*\OO_X(a)$, with polarization given by evaluation in degree $a$.

For a general ordered basis $\ell_1,\ldots,\ell_n$ of $V$ write $R^{[j]}=R/(\ell_1,\ldots,\ell_j)$. Multiplication by $\ell_{j+1}$ on $R^{[j]}$ is injective in high degrees, since $\ell_{j+1}$ avoids all associated primes except possibly the irrelevant ideal. To choose $a$ uniformly, take the generic basis over the function field of $\operatorname{GL}(V)$ and then specialize the finitely many ranks in degrees $a+1,a+2$ on a nonempty open set. The kernel of evaluation of $A$ on the first $j$ basis vectors has dimension $\dim R^{[j]}_{a+1}$. Summing the multiplication sequences gives
\[
 \dim A^{(1)}=\dim R_{a+2}
     =\sum_{j=0}^{n-1}\dim R^{[j]}_{a+1},
\]
since $R^{[n]}_{a+2}=0$. The sum is Cartan's bound.
\end{proof}

\subsection{Sufficiently ample embeddings}

Applying Lemma~\ref{growth} to the generator $1$ of $\OO_X$ shows that degree-$d$ forms separate every subscheme of length at most $d+1$. Thus $d\ge2r-k$ suffices for Theorem~\ref{md} on $\nu_d(X)$. For the formulation in terms of sufficiently ample line bundles in \cite[Conjecture~9]{BBG}, fix a very ample line bundle $L_0$. By Buczy\'nska, Buczy\'nski and Farnik \cite[Proposition~3.6]{BBF} there exists a line bundle $L_1$ such that $L_1\otimes N$ is very ample for every nef $N$. The complete linear series of
\[
 L_0^{\otimes(2r-k)}\otimes L_1\otimes N
\]
has the required separation property. Indeed, multiply the interpolating sections of the first factor by a section of $L_1\otimes N$ nonvanishing on the prescribed finite support.

For $k>r$ no span of length $r$ contains a $k$-plane, even when $X$ has $r$ distinct points. For $X$ a single reduced point and $(r,k)=(2,1)$, the cactus variety is a point while $\Hilb^2(X)$ is empty.

\subsection{Separating the components}

For $k=1$ the use of catalecticants in high degree goes back in
this setting to Buczy\'nska and Buczy\'nski \cite{BB14}.
Buczy\'nska, Buczy\'nski and Farnik \cite{BBF} obtain determinantal
equations for sufficiently ample embeddings. Buczy\'nski and
Keneshlou \cite{BK} study the scheme structure defined by the minors.

For cubics in at least fourteen variables, Ga{\l}\k{a}zka \cite[Proposition~6.9 and Theorem~6.10]{GalThesis} recovers a general scheme of length fourteen from quadrics and determines the two components of the ordinary cactus variety.

For higher-dimensional planes, Ga{\l}\k{a}zka, Ma\'ndziuk and
Rupniewski \cite[Theorem~6.1]{GMR} determine the two components of
$\cK_{8,3}(\nu_d(\PP^N))$ over $\CC$ for $N\ge4$ and $d\ge5$.
Ga{\l}\k{a}zka, Keneshlou and \v{S}ivic
\cite[Theorems~5.3--5.4]{GKS} treat irreducibility for $k=2$ and
lengths $9$ and $10$.

For arbitrary $r$ and $k$ the interpolation degree of the general
scheme on each Hilbert component gives a sufficient bound.
Let $X\subset P$ have at least $r$ distinct closed points. For a
finite subscheme $Z\subset X$ and $j\ge0$ write
\[
 I_Z(j)=\ker[S_j\to H^0(\OO_Z(j))],\qquad
 h_Z(j)=\dim S_j-\dim I_Z(j).
\]
The Hilbert function $h_Z(j)$ is the rank of restriction in degree $j$, equal to
$\dim\spn{\nu_j(Z)}$ for $j\ge1$. Let $u$ be the least integer such that $h_Z(u)=r$ for general $[Z]$ on each component $H$ of $\Hilb^r(X)$ whose general member has $\sigma(Z)\le k$. Lemma~\ref{growth} gives $u\le r-1$.

\begin{Theorem}\label{generic}
Suppose
\begin{equation}\label{genbound}
 d\ge u+1+\min\{u,r-k\}.
\end{equation}
For each such $H$ let $C_H$ be the closure of the union of
$\Gr(k,\spn{\nu_d(Z)})$ over $[Z]\in H$ with $h_Z(u)=r$.
The $C_H$ are precisely the irreducible components of
$\cK_{r,k}(\nu_d(X))$. Each has dimension $\dim H+k(r-k)$, and its general member has a unique spanning scheme of length at most $r$.
\end{Theorem}
\begin{proof}
Put $t=u+1$. On specialization the dimension of
$\spn{\nu_d(Z)}$ can drop, while the dimension of the space of
degree-$t$ equations can increase. We therefore take the two limits
in Grassmannians. On the open subset of $H$ where $h_Z(u)=r$, both $\spn{\nu_d(Z)}$ and $I_Z(t)$ have constant dimension. Take the closure of the graph of
\[
 [Z]\longmapsto\big(\spn{\nu_d(Z)},I_Z(t)\big)
\]
in the product of $H$ with the two Grassmannians. For every point $(Z,L,J)$ of this graph closure,
\begin{equation}\label{limiting}
 \spn{\nu_d(Z)}\subseteq L,\qquad J\subseteq I_Z(t),\qquad JS_{d-t}\subseteq L^\perp .
\end{equation}
These are closed conditions and hold on the graph. We have $\dim L=r$ and $\operatorname{codim}_{S_t}J=r$ even where the evaluation ranks drop. The Grassmann bundle of $k$-planes $E\subseteq L$ is irreducible and projective, with image $C_H$. Since the graph closure projects onto $H$, the first inclusion in \eqref{limiting} places every $k$-plane spanned by a member of $H$ in $C_H$.

To prove that these images cover, take a shortest scheme $Z$ of length at most $r$ spanning a given $E$. Lift $E$ to a $k$-plane in $H^0(\OO_Z(d))^\vee$ and trivialize the twist. The common kernel of the lifted functionals contains no nonzero ideal, since otherwise they would descend to a shorter spanning scheme. The socle argument of Lemma~\ref{minimal} gives $\sigma(Z)\le k$. Adjoin distinct reduced points if necessary to reach length $r$. Openness of the socle condition puts the resulting scheme on a component $H$ as above. Taking closures proves the covering.

Now choose $[Z]\in H$ outside all other components, with $\sigma(Z)\le k$ and $h_Z(u)=r$. Choose $E$ minimal on $Z$ by Lemma~\ref{minimal}. Trivializing by a linear form nonvanishing on $Z$, we identify $\spn{\nu_t(Z)}$ with $H^0(\OO_Z)^\vee$. In this space the image of contraction by $S_{d-t}$ on $E$ is $R_{\le d-t}E$ in the notation of Section~\ref{recognition}. This fills the dual if $d-t\ge r-k$ by Lemma~\ref{dual}. It also fills the dual if $d-t\ge u$, since then all functions on $Z$ occur as multipliers. By \eqref{genbound} one of these inequalities holds. Taking annihilators yields
\begin{equation}\label{ann}
 \{a\in S_t:\lambda(ag)=0\ \text{for all }\lambda\in E,\ g\in S_{d-t}\}
 = I_Z(t).
\end{equation}

The equations $I_Z(t)$ cut out $Z$ on $X$ scheme-theoretically. Otherwise their zero scheme would contain an extension $T\supset Z$ of length $r+1$, obtained by taking a simple quotient of the ideal of $Z$ in that zero scheme. Since $h_T(u)\ge r$, Lemma~\ref{growth} gives $h_T(t)=r+1$, contrary to $I_T(t)=I_Z(t)$.

Suppose $(Z',L',J')$ in the graph closure for some $H'$ has $E\subseteq L'$. Equations \eqref{limiting} and \eqref{ann} give $J'\subseteq I_Z(t)$, hence equality by codimension. Thus $Z'\subseteq Z$, and equal lengths give $Z'=Z$. It follows that $H'=H$ and the graph point is unique, since $h_Z(u)=r$. Thus $E$ lies on $C_H$ alone. The fiber at $E$ has dimension zero, so $\dim C_H=\dim H+k(r-k)$.

These choices of $(Z,E)$ form a nonempty open subset of the Grassmann bundle. The complement has dimension strictly less than $\dim C_H$, so its projective image is a proper closed subset. Thus the argument applies to general $E$. A shorter spanning scheme could be minimized and enlarged to length $r$ as above, yielding $Z$ and contradicting minimality on $Z$.
\end{proof}

\begin{Cor}\label{cubic}
For $X=\PP^N$, $N\ge1$ and $r\ge2$, one may replace $u$ in \eqref{genbound} by $1+r-\min\{r,N+1\}$. For $N\ge r-1$ this gives $d\ge3$ if $k<r$ and $d\ge2$ if $k=r$.
\end{Cor}
\begin{proof}
The general scheme on each component has $h_Z(1)=\min\{r,N+1\}$ by Buczy\'nska and Buczy\'nski \cite[Proposition~4.10]{BB26}. Indeed, choose a scheme on just that component and an affine chart containing it. Vary the $N$ affine coordinates in $H^0(\OO_Z)^N$. Generation as an algebra is open, since it suffices to test monomials of degree at most $r-1$. The condition that the coordinates together with $1$ have maximal rank is also nonempty and open. The resulting irreducible family of embeddings meets this rank locus and stays on the chosen component. Lemma~\ref{growth} now gives the bound on $u$.
\end{proof}

\subsection{The degree for uniqueness}

The bound $2r-k$ also occurs in two familiar uniqueness arguments.
Suppose first that $r\ge2$ distinct Veronese points minimally span
$E$. Write the inclusion $E\hookrightarrow S_d^\vee$ as $\sum_{i=1}^r a_i\otimes \xi_i^{\otimes d}$. The $a_i$ span $E^\vee$ and none vanishes. For any index set $I$ of size $j\ge2$ the $a_i$ with $i\in I$ span at least $k-r+j$ dimensions, and the $\xi_i$ span at least two. Hence for $d\ge2r-k$,
\[
 \dim\spn{a_i:i\in I}+d\big(\dim\spn{\xi_i:i\in I}-1\big)
 \ \ge\ k-r+j+d\ \ge\ 2j .
\]
This is the factor dimension criterion of Lovitz and Petrov \cite[Theorem~2]{LP}, which gives uniqueness among reduced decompositions.

For binary forms over $\CC$, apolarity also treats nonreduced divisors. The resolution of Chipalkatti and Geramita \cite[\S3.1, (6)]{ChG} gives the generator degrees $q_1\le\cdots\le q_{k+1}\le d+1$ of the apolar ideal of a $k$-plane of degree-$d$ forms. Differentiating the Hilbert series numerator at $1$ gives $\sum_iq_i=k(d+2)$, so $q_1+q_2\ge d+k+1$. A shortest spanning divisor of degree $r$ gives $q_1=r$ by the correspondence between apolar generators and secant planes \cite[Proposition~3.8]{ChG}. Thus $d\ge2r-k$ implies $q_2>r$, and the degree-$r$ part of the ideal is a line.

\begin{Example}[Sharpness for uniform uniqueness]\label{sharp}
Take $r\ge2$, $d=2r-k-1$ and two disjoint sets $Z,Z'$ of $r$ points on $\PP^1$. In degree $d$ each spans an $r$-plane, while their union spans dimension $d+1$. Their spans therefore meet in a $k$-plane $E$. Removing one point from either set lowers the intersection dimension to $k-1$, so both sets are minimal for $E$.

For $k=r$ no shorter scheme can span $E$. For $k<r$, if a scheme $T$ of length at most $r-1$ spanned $E$, the span of $Z\cup T$ would have dimension at most $r+(r-1)-k=d$. Lemma~\ref{growth} forces $\ell(Z\cup T)\le d$. Independence of the union then gives $E\subseteq\spn{\nu_d(Z\cap T)}$ by the intersection argument in Lemma~\ref{meet}, contradicting minimality on $Z$. Since evaluation is surjective in all shorter lengths, their incidence images are closed.

For the full scalar tableau in two variables $\FF_A=\OO_{\PP^1}$. If $k<r$, then $d\ge r$, so Theorem~\ref{ma} gives two distinct involutive $r$-planes containing $E$. For $k=r$ the two supporting schemes span the same space at order $r-1$.
\end{Example}

\section{Conclusion}\label{conclusion}

In \eqref{columns} the matrices $M_i$ determine the module structure.
The transpose of evaluation on $h^d$ supplies the generators that
locate the tableau in $A_d$. A change of basis in the first column
leaves the quotient of Theorem~\ref{ma} unchanged.

Return to the dimension question of Bryant et al.\
\cite[Chapter~IV, footnote~7]{BCGGG} and Smith \cite[Section~4]{Smith15}.
For the full tableau in two variables, one matrix and $\dim W$
generators give $s^2+s\dim W$ parameters, of which $s^2$ specify the
frame. For $d\ge s$ the involutive $s$-planes thus form a smooth
irreducible scheme of dimension $s\dim W$, even at a multiple
characteristic. In more variables the matrices must satisfy
\eqref{comm2}. The locus of $s$ distinct characteristics has
dimension $s(n+\dim W-2)$.

The number of jets needed to recover a fixed tableau can be smaller
than the number of arbitrary functions in its Cauchy data. Indeed,
fix $Q$ of length $s$, take $r=s$ and $d\ge2s-1$, and let
$1\le k\le s$. A general $k$-plane in $B_d(Q)$ recovers $B_d(Q)$
as the least solution of \eqref{problem} exactly when
$k\ge\sigma(Q)$. This follows from Lemma~\ref{minimal} and
Theorem~\ref{mb}, since the $k$ functionals must separate every
local socle. In \eqref{pencil} a single Jordan block of size $s$
requires one jet and the zero matrix requires $s$. Both systems
depend on $s$ functions of one variable.

For Grassmann cactus varieties the degree depends on where recovery
is required. On a rational normal curve of degree $2r-k-1$ the spans
of two disjoint divisors of degree $r\ge2$ can meet in a $k$-plane
of least length $r$. Thus $2r-k$ is sharp for uniqueness of a
shortest spanning scheme at every point of that stratum. To
distinguish the components it suffices to recover a general member of
each family. Theorem~\ref{generic} then replaces the uniform bound by
one involving the Hilbert functions of the general members.

For a moving tableau, exterior differentiation tests whether the
chosen spaces of jets admit integral graphs with arbitrary Cauchy
data. At $d>s$ the mixed equations determine the evolution of the
whole quotient. At $d=s\ge2$ the same conclusion holds except
possibly for the quotients on a line described in
Proposition~\ref{line}. There the mixed equations leave one
coefficient of each $R_{ij}a$ undetermined. In
Example~\ref{endpoint}, $s=2$, $e=\partial_x$ and
$R_{yx}f_1=-dx$. This is precisely the coefficient missed by
contraction with $\partial_t$.

\section*{Acknowledgements}
A large language model was used to assist with manuscript drafting,
language editing, checking mathematical arguments, and \LaTeX{} formatting.
The author takes responsibility for the contents of the paper.

\begingroup
\linespread{0.97}\selectfont
\bibliographystyle{sigma}
\bibliography{references}

@article{PDE,
 author={Ait El Manssour, Rida and H{\"a}rk{\"o}nen, Marc and Sturmfels, Bernd},
 title={{Linear PDE with constant coefficients}},
 journal={Glasg. Math. J.},volume={65},year={2023},pages={S2--S27},
 url={https://doi.org/10.1017/S0017089521000355}, doi={10.1017/S0017089521000355}}

@article{BB14,
  author={W. Buczy{\'n}ska and J. Buczy{\'n}ski},
  title={{Secant varieties to high degree Veronese reembeddings, catalecticant matrices and smoothable Gorenstein schemes}},
  journal={J. Algebraic Geom.},
  volume={23},
  year={2014},
  pages={63--90}
}

@misc{BB26,
  author={W. Buczy{\'n}ska and J. Buczy{\'n}ski},
  title={{Apolarity for border cactus decompositions}},
  year={2026},
  eprint={2601.19558}
}

@article{BBF,
  author={W. Buczy{\'n}ska and J. Buczy{\'n}ski and {\L}. Farnik},
  title={{Cactus varieties of sufficiently ample embeddings of projective schemes have determinantal equations}},
  journal={Math. Nachr.},
  volume={299},
  year={2026},
  pages={2332--2358},
  url={https://doi.org/10.1002/mana.70182}, doi={10.1002/mana.70182}
}

@article{BBG,
  author={W. Buczy{\'n}ska and J. Buczy{\'n}ski and M. Ga{\l}{\k{a}}zka},
  title={{Grassmann cactus variety and socle dimension}},
  journal={Bull. Polish Acad. Sci. Math.},
  volume={73},
  year={2025},
  pages={11--18},
  url={https://doi.org/10.4064/ba250729-24-8}, doi={10.4064/ba250729-24-8},
  note={Conjecture numbering follows \href{https://arxiv.org/abs/2507.21586v2}{arXiv:2507.21586v2}}
}

@article{BGL,
  author={J. Buczy{\'n}ski and A. Ginensky and J. M. Landsberg},
  title={{Determinantal equations for secant varieties and the Eisenbud--Koh--Stillman conjecture}},
  journal={J. Lond. Math. Soc. (2)},
  volume={88},
  year={2013},
  pages={1--24},
  url={https://doi.org/10.1112/jlms/jds073}, doi={10.1112/jlms/jds073}
}

@article{BJ,
  author={J. Buczy{\'n}ski and J. Jelisiejew},
  title={{Finite schemes and secant varieties over arbitrary characteristic}},
  journal={Differential Geom. Appl.},
  volume={55},
  year={2017},
  pages={13--67},
  url={https://doi.org/10.1016/j.difgeo.2017.08.004}, doi={10.1016/j.difgeo.2017.08.004}
}

@misc{BK,
  author={J. Buczy{\'n}ski and H. Keneshlou},
  title={{Cactus scheme, catalecticant minors, and scheme theoretic equations}},
  year={2024},
  eprint={2410.21908}
}

@article{CG,
  author={F. Catanese and L. G{\"o}ttsche},
  title={{$d$-very-ample line bundles and embeddings of Hilbert schemes of 0-cycles}},
  journal={Manuscripta Math.},
  volume={68},
  year={1990},
  pages={337--341},
  url={https://doi.org/10.1007/BF02568768}, doi={10.1007/BF02568768}
}

@article{ChG,
  author={J. Chipalkatti and A. V. Geramita},
  title={{On parameter spaces for Artin level algebras}},
  journal={Michigan Math. J.},
  volume={51},
  year={2003},
  pages={187--207},
  url={https://doi.org/10.1307/mmj/1049832900}, doi={10.1307/mmj/1049832900}
}

@misc{CLPS,
  author={D. Choi and J. Lacini and J. Park and J. Sheridan},
  title={{Singularities and syzygies of secant varieties of smooth projective varieties}},
  year={2025},
  eprint={2502.19703}
}

@article{Cools,
  author={F. Cools},
  title={{On the singular locus of Grassmann secant varieties}},
  journal={Bull. Belg. Math. Soc. Simon Stevin},
  volume={16},
  year={2009},
  pages={799--803},
  url={https://doi.org/10.36045/bbms/1260369399}, doi={10.36045/bbms/1260369399}
}

@phdthesis{GalThesis,
 author={Maciej Ga{\l}{\k{a}}zka},
 title={{Secant varieties, Waring rank and generalizations from algebraic geometry viewpoint}},
 school={University of Warsaw},year={2023},
 url={https://www.mimuw.edu.pl/~jabu/teaching/Theses/PhD_thesis_Galazka.pdf}}

@misc{GKS,
  author={M. Ga{\l}{\k{a}}zka and H. Keneshlou and K. {\v S}ivic},
  title={{Components of Hilbert schemes of low degree and smoothable algebras}},
  year={2025},
  eprint={2512.09428}
}

@article{GMR,
  author={M. Ga{\l}{\k{a}}zka and T. Ma{\'n}dziuk and F. Rupniewski},
  title={{Distinguishing secant from cactus varieties}},
  journal={Found. Comput. Math.},
  volume={23},
  year={2023},
  pages={1167--1214}
}

@book{IL,
 author={Thomas A. Ivey and Joseph M. Landsberg},
 title={{Cartan for Beginners: Differential Geometry via Moving Frames and Exterior Differential Systems}},
 series={Graduate Studies in Mathematics},volume={175},edition={2nd},
 publisher={American Mathematical Society},address={Providence, RI},year={2016},
 url={https://doi.org/10.1090/gsm/175}, doi={10.1090/gsm/175}}

@misc{JJ,
  author={J. Jagie{\l}{\l}a and J. Jelisiejew},
  title={{Unrestrictions and concise secant varieties}},
  year={2026},
  eprint={2604.24879}
}

@article{JK,
  author={J. Jelisiejew and H. Keneshlou},
  title={{On the construction of $k$-regular maps to Grassmannians via algebras of socle dimension two}},
  journal={Ann. Sc. Norm. Super. Pisa Cl. Sci. (5)},
  volume={25},
  year={2024},
  pages={1763--1798}
}

@article{LandMinimal,
  author={J. M. Landsberg},
  title={{Minimal submanifolds defined by first-order systems of PDE}},
  journal={J. Differential Geom.},
  volume={36},
  year={1992},
  pages={369--415},
  url={https://doi.org/10.4310/jdg/1214448747}, doi={10.4310/jdg/1214448747}
}

@article{Landsberg,
  author={J. M. Landsberg},
  title={{Exterior differential systems, Lie algebra cohomology, and the rigidity of homogenous varieties}},
  journal={Arch. Math. (Brno)},
  volume={44},
  year={2008},
  pages={419--447}
}

@article{LR,
  author={J. M. Landsberg and C. Robles},
  title={{Fubini--Griffiths--Harris rigidity and Lie algebra cohomology}},
  journal={Asian J. Math.},
  volume={16},
  year={2012},
  pages={561--586},
  url={https://doi.org/10.4310/AJM.2012.v16.n4.a1}, doi={10.4310/AJM.2012.v16.n4.a1}
}

@article{LP,
  author={B. Lovitz and F. Petrov},
  title={{A generalization of Kruskal's theorem on tensor decomposition}},
  journal={Forum Math. Sigma},
  volume={11},
  year={2023},
  pages={e27},
  url={https://doi.org/10.1017/fms.2023.20}, doi={10.1017/fms.2023.20}
}

@article{Stahl,
  author={S{\ae}d{\'e}n St{\aa}hl, Gustav},
  title={{Gotzmann's persistence theorem for finite modules}},
  journal={J. Algebra},
  volume={477},
  year={2017},
  pages={278--293},
  url={https://doi.org/10.1016/j.jalgebra.2017.01.013}, doi={10.1016/j.jalgebra.2017.01.013}
}

@article{Skjelnes,
  author={R. M. Skjelnes},
  title={{Quot schemes in Grassmannians}},
  journal={Indiana Univ. Math. J.},
  volume={67},
  year={2018},
  pages={623--643},
  url={https://doi.org/10.1512/iumj.2018.67.6301}, doi={10.1512/iumj.2018.67.6301}
}

@article{Smith15,
  author={A. D. Smith},
  title={{Constructing involutive tableaux with Guillemin normal form}},
  journal={SIGMA},
  volume={11},
  year={2015},
  pages={053, 14~pages},
  url={https://doi.org/10.3842/SIGMA.2015.053}, doi={10.3842/SIGMA.2015.053}
}

@article{Smith19,
  author={A. D. Smith},
  title={{Involutive tableaux, characteristic varieties, and rank-one varieties in the geometric study of PDEs}},
  journal={Banach Center Publ.},
  volume={117},
  year={2019},
  pages={57--112},
  url={https://doi.org/10.4064/bc117-3}, doi={10.4064/bc117-3}
}

@misc{Stacks,year={2026},author={{The Stacks Project Authors}},title={{The Stacks Project}},
 howpublished={Applications of {Zariski}'s main theorem, I, \href{https://stacks.math.columbia.edu/tag/02LS}{Tag 02LS}}}

@book{BCGGG,
 author={R. L. Bryant and S. S. Chern and R. B. Gardner and H. L. Goldschmidt and P. A. Griffiths},
 title={{Exterior Differential Systems}},
 series={Mathematical Sciences Research Institute Publications}, volume={18},
 publisher={Springer}, address={New York}, year={1991},
 url={https://doi.org/10.1007/978-1-4613-9714-4},doi={10.1007/978-1-4613-9714-4}}

@article{Guillemin,
 author={V. Guillemin},
 title={{Some algebraic results concerning the characteristics of overdetermined partial differential equations}},
 journal={Amer. J. Math.},volume={90},year={1968},pages={270--284}}

@article{MR,
  author={S. Monavari and A. T. Ricolfi},
  title={{On the motive of the nested Quot scheme of points on a curve}},
  journal={J. Algebra},volume={610},year={2022},pages={99--118},
  url={https://doi.org/10.1016/j.jalgebra.2022.07.011}, doi={10.1016/j.jalgebra.2022.07.011}}

@article{Cartan01,
 author={Cartan, {\'E}lie},
 title={{Sur l'int\'egration des syst\`emes d'\'equations aux diff\'erentielles totales}},
 journal={Ann. Sci. \'Ecole Norm. Sup. (3)},volume={18},year={1901},pages={241--311},
 url={https://doi.org/10.24033/asens.495},doi={10.24033/asens.495}}

@article{Cartan04,
 author={Cartan, {\'E}lie},
 title={{Sur la structure des groupes infinis de transformations}},
 journal={Ann. Sci. \'Ecole Norm. Sup. (3)},volume={21},year={1904},pages={153--206},
 url={https://doi.org/10.24033/asens.538},doi={10.24033/asens.538}}

@article{Cartan11,
 author={Cartan, {\'E}lie},
 title={{Sur les syst\`emes en involution d'\'equations aux d\'eriv\'ees partielles du second ordre \`a une fonction inconnue de trois variables ind\'ependantes}},
 journal={Bull. Soc. Math. France},volume={39},year={1911},pages={352--443},
 url={https://doi.org/10.24033/bsmf.890},doi={10.24033/bsmf.890}}

@article{Cartan31,
 author={Cartan, {\'E}lie},
 title={{Sur la th\'eorie des syst\`emes en involution et ses applications \`a la relativit\'e}},
 journal={Bull. Soc. Math. France},volume={59},year={1931},pages={88--118},
 url={https://doi.org/10.24033/bsmf.1175},doi={10.24033/bsmf.1175}}

@book{Cartan45,
 author={Cartan, {\'E}lie},
 title={{Les syst\`emes diff\'erentiels ext\'erieurs et leurs applications g\'eom\'etriques}},
 series={Actualit\'es Scientifiques et Industrielles},number={994},
 publisher={Hermann},address={Paris},year={1945}}

@article{Bryant00,
 author={R. L. Bryant},
 title={{Calibrated embeddings in the special Lagrangian and coassociative cases}},
 journal={Ann. Global Anal. Geom.},volume={18},year={2000},pages={405--435},
 url={https://doi.org/10.1023/A:1006780703789},doi={10.1023/A:1006780703789}}

@article{BGY,
 author={R. L. Bryant and P. A. Griffiths and D. Yang},
 title={{Characteristics and existence of isometric embeddings}},
 journal={Duke Math. J.},volume={50},year={1983},pages={893--994},
 url={https://doi.org/10.1215/S0012-7094-83-05040-8},doi={10.1215/S0012-7094-83-05040-8}}

@book{BGG,
 author={R. L. Bryant and P. A. Griffiths and D. A. Grossman},
 title={{Exterior Differential Systems and Euler--Lagrange Partial Differential Equations}},
 series={Chicago Lectures in Mathematics},
 publisher={University of Chicago Press},address={Chicago, IL},year={2003},
 url={https://press.uchicago.edu/ucp/books/book/chicago/E/bo3637779.html},eprint={math/0207039}}

@incollection{Thom73,
 author={Thom, Ren\'e},
 title={{La science malgr\'e tout\ldots}},
 booktitle={{Encyclop{\ae}dia Universalis, Vol.~17, Organum}},
 publisher={Encyclop{\ae}dia Universalis},address={Paris},
 year={1973},pages={5--10},
 url={https://webhomes.maths.ed.ac.uk/~v1ranick/papers/thom/data/1973f1.pdf}}
\endgroup
\LastPageEnding
\end{document}